\documentclass[10pt,twoside]{article}
\usepackage[T1]{fontenc}
\usepackage{lmodern}
\usepackage[a4paper,left=25mm,right=25mm,top=25mm,bottom=25mm,headheight=14pt,headsep=22pt]{geometry}
\usepackage{amsmath,amssymb,amsthm,mathtools,esint}
\usepackage{fancyhdr,setspace,needspace,color}
\usepackage{cite}
\usepackage{xurl}
\usepackage[hidelinks,unicode,hypertexnames=false]{hyperref}
\hypersetup{pdftitle={Hausdorff gauge estimates for the singular set of the three-dimensional hyperdissipative Navier--Stokes equations},pdfsubject={General Hausdorff gauges and local dissipation}}
\allowdisplaybreaks[2]
\numberwithin{equation}{section}
\newtheoremstyle{paperplain}{6pt}{5pt}{\itshape}{}{\bfseries}{.}{.5em}{}
\newtheoremstyle{paperdefinition}{6pt}{5pt}{\normalfont}{}{\bfseries}{.}{.5em}{}
\theoremstyle{paperplain}
\newtheorem{theorem}{Theorem}[section]
\newtheorem{proposition}[theorem]{Proposition}
\newtheorem{lemma}[theorem]{Lemma}
\newtheorem{definition}[theorem]{Definition}
\newtheorem{remark}[theorem]{Remark}
\newtheorem*{remark*}{Remark}
\usepackage{bm}
\newcommand{\bu}{\bm{u}}
\newcommand{\bv}{\bm{v}}
\newcommand{\bU}{\bm{U}}
\newcommand{\bW}{\bm{W}}
\newcommand{\bF}{\bm{F}}
\newcommand{\bfv}{\bm{f}}
\newcommand{\bx}{\bm{x}}
\newcommand{\bX}{\bm{X}}
\newcommand{\bxi}{\bm{\xi}}
\newcommand{\R}{\mathbb R}
\newcommand{\bgrad}{\overline{\nabla}}
\newcommand{\bz}{\bm{z}}
\newcommand{\bw}{\bm{w}}
\newcommand{\bzeta}{\bm{\zeta}}
\newcommand{\bcQ}{\bm{c}_Q}
\newcommand{\calT}{\mathcal T}
\newcommand{\dd}{\,\mathrm d}
\newcommand{\ind}{\mathbf 1}
\DeclareMathOperator*{\esssup}{ess\,sup}
\title{Hausdorff gauge estimates for the singular set of the three-dimensional hyperdissipative Navier--Stokes equations}
\author{ Q{\sc iao} L{\sc iu}\thanks{School of Mathematics and Statistics, HNP-LAMA, Central South University, Changsha, Hunan 410083, P. R. China.
\quad
        e-mail: \texttt{liuqiaomath@csu.edu.cn; liuqao2005@163.com.}} 
    \,\,
    {\sc and }  J{\sc iuyuan} P{\sc eng}\thanks{School of Mathematics and Statistics, HNP-LAMA, Central South University, Changsha, Hunan 410083, P. R. China.\quad
        e-mail: \texttt{pjy2025@csu.edu.cn.}
    }}
\date{}

\makeatletter
\renewcommand{\@maketitle}{%
  \newpage\null\vskip .65em
  \begin{center}%
    {\Large\bfseries\@title\par}%
    \vskip 1em
    {\large\lineskip .5em\begin{tabular}[t]{c}\@author\end{tabular}\par}%
  \end{center}%
  \vskip .45em
}
\makeatother

\begin{document}
\maketitle
\begin{abstract}
Let $\mathcal S$ be the interior spacetime singular set of a finite-energy suitable weak solution of the three-dimensional (3D) Navier--Stokes equations with fractional dissipation $(-\Delta)^a$, $1<a<5/4$. For any $r_*>0$, let gauge $h(r)=r^{5-4a}m(r)$ with $m:(0,r_*]\to[1,\infty)$ nonincreasing, $h(r)$ nondecreasing, and $\lim_{r\downarrow 0}h(r)=0$. 
We prove that $\mathcal S$ has zero parabolic Hausdorff measure, i.e., $\mathcal{H}_{d_a}^{h}(\mathcal{S})=0$, whenever $\int_0^{r_*}\dd r/(r\sqrt{m(r)})=\infty$. When this integral converges, we establish an $h$-nullity criterion in terms of the growth of scaled local dissipation. In particular, $\mathcal S$ has zero parabolic Hausdorff measure for the logarithmic gauges $h(r)=r^{5-4a}(\log(1/r))^\gamma$ with $0<\gamma\le 2$. Our proof combines a local comparison of extension energies, a height-weighted mixed-norm trace estimate, locally normalized Frostman measures, and a shifted dyadic grid covering argument.
\end{abstract}


\medskip


\tableofcontents

\section{Introduction}\label{sec:introduction}

We consider the three-dimensional (3D) incompressible Navier--Stokes system with fractional dissipation
\begin{equation}\label{eq:NS}
\begin{cases}
\partial_t\bu+(-\Delta)^a\bu+(\bu\cdot\nabla)\bu+\nabla\pi=0 &\text{in }\R^3\times(0,T),
\\
\nabla\cdot\bu=0 &\text{in }\R^3\times(0,T),
\\
\bu(\bx,0)=\bu_0(\bx)&\text{for }\bx\in\R^3,
\end{cases}
\end{equation}
where  $1<a<5/4$ and $0<T\le\infty$. Here, $\bu(\bx,t)\in\R^3$ and $\pi(\bx,t)\in\R$ denote the unknown velocity field and pressure, respectively. The initial datum $\bu_0\in L^2(\R^3;\R^3)$ is divergence-free. The fractional Laplacian $(-\Delta)^a$ is the Fourier multiplier with symbol $|\bxi|^{2a}$.
\smallbreak

The system \eqref{eq:NS} is hypodissipative for $0<a<1$ and hyperdissipative for $a>1$. At $a=1$, it coincides with the classical Navier--Stokes equations. For $a\ge 5/4$, global classical solutions exist for every smooth, sufficiently rapidly decaying divergence-free initial datum~\cite{Lions,CDLM}. Closer to the critical threshold, Colombo and Haffter~\cite{Colombo-Haffter} established global regularity for exponents slightly below $5/4$ with data in bounded subsets of $H^\delta(\R^3)$ ($0<\delta\le 1$). In the logarithmically supercritical regime, Tao~\cite{Tao} proved that global regularity persists under a logarithmic weakening of $(-\Delta)^{5/4}$, and Barbato, Morandin, and Romito~\cite[Theorem~1.1 and Remark~2.9]{BMR} subsequently established the weaker integral criterion conjectured by Tao.
\smallbreak

When $a<5/4$, the global existence of classical solutions remains a major open problem~\cite{CDLM}. A natural approach to understanding potential blow-up is partial regularity theory, which aims to bound the size of the spacetime singular set $\mathcal{S}$. Let us briefly recall the main developments for the classical case $a=1$. In a series of papers \cite{scheffer1976,scheffer1977,scheffer1980}, Scheffer studied the
Hausdorff measure of the possible singular set for weak solutions of the 3D Navier--Stokes equations. In \cite{CKN}, Caffarelli, Kohn, and Nirenberg introduced the
notion of suitable weak solutions, established an $\varepsilon$-regularity criterion and proved that the one-dimensional parabolic Hausdorff measure of the singular set is zero for any suitable weak solution of the 3D
Navier--Stokes equations, i.e., $\mathcal{H}^1_{d_1}(\mathcal{S})=0$\footnote{Here, $\mathcal{S}$ is the singular set of the suitable weak solution $\bu$ to \eqref{eq:NS}. As in \cite{CKN,CDLM}, we say that a point $\bz_0 = (\bx_0, t_0) \in \mathbb{R}^3 \times (0, T)$ is regular for $\bu$ if there exists an open spacetime neighborhood $\mathcal{O}_{\bz_0} \subset \mathbb{R}^3 \times (0, T)$ of $\bz_0$ such that
\[ |\bu(\bz)| \le C < \infty \]
for almost every point $\bz = (\bx, t) \in \mathcal{O}_{\bz_0}$. In fact, if $\bz_0$ is a regular point, then it can be proven that the function $\bz \mapsto \bu(\bz)$ with $\bz \in \mathcal{O}_{\bz_0}$ is a H\"{o}lder continuous representative in a neighborhood of $\bz_0$ (see \cite{CKN,CDLM}). The complement of the set of regular points is the singular set $\mathcal{S}$, which is relatively closed in $\R^3\times(0,T)$.
}. A simplified proof was given later by Lin in \cite{FLin}. 
 Tian and Xin \cite{TianXin1999} proved
a local uniform $L^\infty$ bound of $\nabla \bu$ for smooth solutions when either the scaled local $L^2$ norm of the vorticity or the scaled local total energy is small. A natural finer problem asks whether the Hausdorff dimension estimate of the singular set $\mathcal{S}$ can be further strengthened.
Choe and Lewis \cite{CL} considered this problem and proved a dimension improvement on strata with bounded scale-invariant quantities and the logarithmic refinement
\[
 \mathcal H_{d_1}^{h_\beta(r)}(\mathcal{S})=0,\qquad
 h_\beta(r)=r\big(\log(\frac{e}{r})\big)^\beta,\qquad 0\le\beta<\frac{3}{44}.
\]
The range of $\beta$ was successively extended to $0\le\beta<1/6$ by Choe and Yang~\cite{CY}, to \mbox{$0\le\beta<27/113$} by Ren, Wang, and Wu~\cite{RWW}, and to $0\le\beta<4/11$ by Wang, Wu, and Zhou~\cite{WWZ}.
Lei and Ren~\cite[Theorem~A]{LR} proved the estimate for $\beta=1$. In Remark~7 of \cite{LR}, the authors observed that it also holds for the larger gauge
\[
h(r)=r\log(e/r)\log\log\log(e/r).
\]
Lin~\cite{Lin2026Gauge} established the estimate for $\beta=2$ and further refined it using finite products of squared iterated logarithms.

\smallbreak

As for \eqref{eq:NS} with $a\neq 1$, 
Tang and Yu \cite{TY,TYErr} studied partial regularity in the range $3/4<a<1$, and proved that
suitable weak solutions of \eqref{eq:NS} satisfy $\mathcal{H}_{d_a}^{5-4a}(\mathcal{S})=0$.  The endpoint $a=3/4$ was treated by Chen and Wei~\cite{CW} and, in a more general setting, by Ren, Wang, and Wu~\cite{RWW16}.
For the hyperdissipative case, i.e., $1<a<5/4$,  Katz and Pavlovi\'c~\cite{KP} proved that the spatial singular set at the first blow-up time of a smooth solution has Hausdorff dimension at most $5-4a$. Coiculescu~\cite{Coiculescu} obtained the same dimension bound for an averaged model exhibiting finite-time blow-up. For Leray--Hopf weak solutions of~\eqref{eq:NS} with initial data in $H^1(\R^3)$, O\.za\'nski~\cite{Ozanski} established a uniform covering estimate for the spatial singular sets at the right endpoints of all intervals of regularity. In particular, their union has Hausdorff dimension at most $5-4a$. Recently, for $1<a<5/4$,  Colombo, De Lellis and Massaccesi \cite[Theorem 1.2]{CDLM} proved the existence of suitable weak solutions, established an $\varepsilon$-regularity criterion and proved the nullity of the $5-4a$ dimensional parabolic
Hausdorff measure of the singular set, i.e., $\mathcal H^{5-4a}_{d_a}(\mathcal{S})=0$. 
Liu \cite{Liu2026} established a gradient-based $\varepsilon$-regularity criterion and bounded the number of singular points at a fixed time.
\smallbreak

Inspired by \cite{CL,CY,RWW,WWZ,LR,Lin2026Gauge} on the classical Navier--Stokes equations,  our main objective in this paper is to refine the parabolic Hausdorff measure estimates for the singular set $\mathcal{S}$ of system \eqref{eq:NS} with $1<a<5/4$. To be more specific, let us introduce some notation. The natural metric associated with the scaling of~\eqref{eq:NS} is
\begin{equation}\label{eq:metric}
d_a\bigl((\bx,t),(\bx',t')\bigr)
=\max\left\{|\bx-\bx'|,
|t-t'|^{1/(2a)}\right\}.
\end{equation}
For $\bz=(\bx_{\bz},t_{\bz})\in\R^3\times\R$ and $r>0$, define the backward parabolic cylinder and its extension~by
\begin{equation}\label{eq:backward-cylinder}
\begin{aligned}
Q_r(\bz)
=B_r(\bx_{\bz})
\times(t_{\bz}-r^{2a},t_{\bz})
\text{ and }
Q_r^*(\bz)
=B_r(\bx_{\bz})
\times(0,r)\times(t_{\bz}-r^{2a},t_{\bz}),
\end{aligned}
\end{equation}
where $B_r(\bx_{\bz})$ is the open ball of radius $r$ centered at $\bx_{\bz}$ in $\R^3$. Let $r_*>0$. By a Hausdorff gauge we mean a continuous nondecreasing function $h:(0,r_*]\to(0,\infty)$ such that $h(r)\to0$ as $r\downarrow0$. For $F\subset\R^3\times\R$, we define the associated parabolic Hausdorff measure by
\begin{equation}\label{eq:hausdorff}
\mathcal H^h_{d_a}(F)
=\lim_{\delta\downarrow0}
\inf\Big\{
\sum_j h(r_j):
F\subset\bigcup_j Q_{r_j}(\bz_j),\quad
0<r_j<\delta
\Big\}.
\end{equation}
The infimum is taken over all finite or countably infinite covers of $F$ by such cylinders, with arbitrary $\bz_j\in\R^3\times\R$. 
Throughout the paper, the gauges have the form $h(r)=r^{5-4a}m(r)$, where $m:(0,r_*]\to[1,\infty)$ satisfies
\begin{equation}\label{eq:gauge}
\begin{aligned}
m(s)\ge& m(r),\quad s^{5-4a}m(s)\le r^{5-4a}m(r)
\quad(0<s<r\le r_*),\text{ and }\, \lim_{r\downarrow0}r^{5-4a}m(r)=0.
\end{aligned}
\end{equation}
Our main result reads as follows.

\begin{theorem}[Hausdorff gauge criterion]\label{thm:main}
Fix $a\in(1,5/4)$.  Let $0<T\le\infty$ and let $(\bu,\pi)$ be a finite-energy suitable weak solution of~\eqref{eq:NS} on $\R^3\times(0,T)$ in the sense of Definition~\ref{def:suitable}. There exists a constant $\varepsilon_*(a)>0$, depending only on $a$, such that the following statements hold for every $m:(0,r_*]\to[1,\infty)$ satisfying~\eqref{eq:gauge} and $h(r)=r^{5-4a}m(r)$.
\begin{enumerate}
\renewcommand{\labelenumi}{\textup{(\roman{enumi})}}
\item If $\int_0^{r_*}\frac{\dd r}{r\sqrt{m(r)}}=\infty$, then
\begin{equation}\label{eq:main-divergent}
\mathcal H^h_{d_a}(\mathcal S)=0.
\end{equation}
\item If $\int_0^{r_*}\frac{\dd r}{r\sqrt{m(r)}}<\infty$, then
\begin{equation}\label{eq:main-convergent}
\mathcal H^h_{d_a}
\Big(
\mathcal S\cap
\big\{\bz:
\limsup_{r\downarrow0}
\frac{\mathcal E(\bz,r)}
{\Psi_m(r)^2}
\le\varepsilon_*(a)
\big\}
\Big)=0,  
\end{equation}
where
\begin{equation}\label{eq:Psi}
\Psi_m(r)=\sqrt{m(r)}
\int_0^r\frac{\dd\rho}{\rho\sqrt{m(\rho)}},
\qquad 0<r\le r_*,
\end{equation}
and $\mathcal E$ denotes the scaled local dissipation
\begin{equation}\label{eq:E}
\mathcal E(\bz,r)
:=r^{4a-5}\int_{Q_r^*(\bz)}
|\bgrad\bW|^2y^b
\dd\bx\dd y\dd t.
\end{equation}
Here, $b=3-2a\in(1/2,1)$, $y>0$ is the extension variable, and $\bgrad=(\nabla,\partial_y)$.
The matrix field $\bW$ is the Caffarelli--Silvestre extension of the velocity gradient $\nabla\bu$ associated with $(-\Delta)^{a-1}$ (see Definition~\ref{def:extensions}).
\end{enumerate}
\end{theorem}

\begin{remark}\label{rem-1}
The two monotonicity conditions in~\eqref{eq:gauge} imply
\begin{equation}\label{eq:gauge-log-continuity}
0\le\log m(s)-\log m(r)
\le(5-4a)\log\frac rs,
\qquad 0<s<r\le r_*.
\end{equation}
Thus $m$ is continuous on $(0,r_*]$, and $h$ is a Hausdorff gauge. Since $m$ is nonincreasing, we also have
\begin{equation}\label{eq:doubling}
h(\lambda r)\le\lambda^{5-4a}h(r),
\qquad \lambda\ge1,\quad 0<\lambda r\le r_*.
\end{equation}
By~\eqref{eq:hausdorff}, any set of zero $h$-measure also has zero $\widetilde h$-measure for every gauge $\widetilde h$ satisfying $\widetilde h(r)\le Ch(r)$ for all sufficiently small $r$, even if $\widetilde h(r)/r^{5-4a}$ is not monotone.
\end{remark}

\Needspace{6\baselineskip}
\begin{remark}[Consequences for the singular set]\label{rem:gauge-consequences}
Write $L_1(r)=\log(1/r)$ and define $L_{j+1}(r)=\log L_j(r)$ recursively for $j\ge1$. In each of the following examples, we take $r_*$ sufficiently small.
\begin{enumerate}
\renewcommand{\labelenumi}{\textup{(\roman{enumi})}}
\item Fix an integer $k\ge1$ and let $\gamma_1,\ldots,\gamma_k\in[0,2]$. Set
\[
m(r)=\prod_{j=1}^kL_j(r)^{\gamma_j},
\qquad h(r)=r^{5-4a}m(r).
\]
These weights satisfy \eqref{eq:gauge}. Taking $r_*$ small enough
that $L_j\ge1$ for $1\le j\le k$, it is easy to see for $0<\rho<r_*$
\[
\int_\rho^{r_*}\frac{\dd r}{r\sqrt{m(r)}}
\ge \int_\rho^{r_*}\frac{\dd r}{rL_1(r)\cdots L_k(r)}
=L_{k+1}(\rho)-L_{k+1}(r_*)\longrightarrow\infty
\quad(\text{as } \rho\downarrow0).
\]
 Then Theorem~\ref{thm:main}\textup{(i)}  yields
\[
\mathcal H^h_{d_a}(\mathcal S)=0.
\]
Thus the logarithmic refinements discussed above for $a=1$ apply throughout the hyperdissipative range $1<a<5/4$.

\item For $\gamma>2$, set
\[
m(r)=L_1(r)^\gamma,\qquad
h(r)=r^{5-4a}m(r).
\]
Substituting $s=L_1(\rho)$ in~\eqref{eq:Psi} gives
\[
\Psi_m(r)=L_1(r)^{\gamma/2}\int_{L_1(r)}^\infty s^{-\gamma/2}\dd s
=\frac{2L_1(r)}{\gamma-2}.
\]
Thus Theorem~\ref{thm:main}\textup{(ii)} yields
\[
\mathcal H^h_{d_a}
\Big(
\mathcal S\cap
\Big\{\bz:
\limsup_{r\downarrow0}
\frac{\mathcal E(\bz,r)}{L_1(r)^2}
\le\frac{4\varepsilon_*(a)}{(\gamma-2)^2}
\Big\}
\Big)=0.
\]
In particular, the set of singular points at which $\mathcal E(\bz,r)=o(L_1(r)^2)$ as $r\downarrow0$ has zero parabolic Hausdorff measure for every gauge $h(r)=r^{5-4a}L_1(r)^\gamma$ with $\gamma>2$.
\item For $0\le M<\infty$, let
\[
\mathcal S_M=\mathcal S\cap
\big\{\bz:
\limsup_{r\downarrow0}
\mathcal E(\bz,r)\le M\big\}.
\]
For $0<\beta<5-4a$, set
\[
m(r)=r^{-\beta},\quad h(r)=r^{5-4a-\beta},\quad r\in (0,r_*]  \text{ with } 0<r_*<1.
\]
Since $\Psi_m(r)=2/\beta$, Theorem~\ref{thm:main}\textup{(ii)} yields
\[
\mathcal H^{5-4a-\beta}_{d_a}(\mathcal S_M)=0
\qquad\text{whenever }\beta^2M\le4\varepsilon_*(a).
\]
For $M>0$, letting $\beta$ approach $\min\{5-4a,2\sqrt{\varepsilon_*(a)/M}\}$ from below yields
\[
\dim_{H,d_a}\mathcal S_M
\le\max\Big\{0,5-4a-2\sqrt{\frac{\varepsilon_*(a)}M}\Big\}
<5-4a,
\]
where $\dim_{H,d_a}$ denotes the Hausdorff dimension with respect to $d_a$.
\end{enumerate}
\end{remark}

\textbf{Strategy of the proof and main difficulties.} Although logarithmic Hausdorff gauge estimates have been established for the classical 3D Navier--Stokes equations, their extension to the hyperdissipative setting presents additional analytical difficulties. In particular, fractional dissipation is naturally represented through a weighted extension in an additional spatial variable (see Definition \ref{def:extensions}).
Our strategy adapts the scale-recurrence and Frostman-measure framework of Lin~\cite[Lemmas~2--4]{Lin2026Gauge} from the classical 3D Navier--Stokes equations to the hyperdissipative setting $1<a<5/4$. At a singular point, $\varepsilon$-regularity keeps a scale-invariant quantity $\mathcal Y$ uniformly bounded away from zero (see Lemma \ref{lem:sym-regularity}), whereas local estimates bound its value at a smaller scale by $\frac14\mathcal Y$ at the preceding scale plus a dissipation term (see \eqref{eq:mixed-recurrence} below). Thus, for a point to remain singular, the accumulated dissipation must compensate for the geometric contraction across scales.
\smallbreak

Two difficulties arise in the fractional setting. First, the local energy inequality~\eqref{eq:LEI} in Definition \ref{def:suitable} controls the Yang extension $\bU$ of the velocity (see Definition \ref{def:extensions}), whereas the dissipation $\mathcal E$ in Theorem~\ref{thm:main} involves the Caffarelli--Silvestre extension $\bW$ of $\nabla\bu$. Although their energies are proportional over all of $\R^4_+$, a local comparison requires a spatial cutoff that enlarges the cylinder and introduces a nonlocal velocity tail (Lemma~\ref{lem:spatial-extension-comparison}). Together with an $L^2$-best affine approximation of the velocity, this yields the mixed-norm scale recurrence in Lemma~\ref{lem:recurrence}.
\smallbreak

Second, unlike the classical case $a=1$---where the dissipation involves only $\nabla\bu$ and can be controlled directly via spacetime mixed norms (such as the spatial $L^{12/7}_{\bx}$ estimate in~\cite[Lemma~4]{Lin2026Gauge})---the fractional dissipation in the hyperdissipative regime $1<a<5/4$ is encoded in the additional extension variable $y>0$. Summing the localized dissipation over nested cylinders across scales therefore introduces substantial vertical overlap that cannot be handled by the classical $a=1$ arguments. To overcome this obstruction, we retain in the scale recurrence a weighted $L_t^2 L^p_{(\bx,y)}$-mixed norm $e(\bz,r)$ of $\bgrad\bW$ (see \eqref{eq:quantities}) with the specific sub-quadratic exponent $p=(5-a)/2<2$. By H\"older's inequality, the strict gap $p<2$ allows us to extract a positive power $(\frac{y}{\ell_n})^\eta$ of the relative height (with $\eta=\frac{(2-a)(a-1)}{5-a}>0$, which degenerates to $\eta=0$ as $a\downarrow1$). For fixed $y$, this factor decays geometrically as the spatial scale $\ell_n$ increases, thereby decoupling the vertical overlap across scales. Combining this mechanism with a height-weighted trace estimate on time-truncated dyadic boxes (Lemma~\ref{lem:height-mass-trace} and Proposition~\ref{prop:mixed-dyadic-trace}) yields the cumulative weighted bound in Proposition~\ref{prop:mixed-cumulative}.
\smallbreak


Finally, if a compact subset of the singular set has positive $h$-measure,
we localize a Frostman measure $\mu$ to a compact set $\Sigma$ at scale $R$.
The weight $1/\sqrt{m(r)}$ in the logarithmic recurrence cancels the factor
$\sqrt{m(r)}$ from the mass bound. The resulting sum is comparable to
$\int_0^R\dd r/(r\sqrt{m(r)})$. If this integral diverges, the finite total
dissipation gives a contradiction. If it converges, the lower bound
$\mu(\Sigma)\ge h(R)/2$ (Lemma~\ref{lem:gauge-frostman}) and the initial-scale estimate in
Lemma~\ref{lem:sym-initial-error} allow us to compare both terms on the
right of~\eqref{eq:mixed-cumulative} with the same integral. The assumed
smallness of the dissipation then gives the contradiction.
\smallbreak

\textbf{Organization of the paper.} Section \ref{sec:local} establishes the local estimates and scale
recurrence. Section \ref{sec:weighted} sums the recurrence against a measure on the singular set. Section \ref{sec:mainproof} proves
Theorem \ref{thm:main} by combining the resulting estimate with the local normalization of a Frostman
measure.
\smallbreak

\textbf{Conventions and notation.} Throughout the paper, we fix $1<a<5/4$ and assume that $m$ satisfies~\eqref{eq:gauge}. We write $B_r=B_r(0)$, $Q_r=Q_r(0,0)$, and $Q_r^*=Q_r^*(0,0)$. When the center $\bz$ is fixed, we omit it from the notation, writing, for instance, $\mathcal E(r)=\mathcal E(\bz,r)$. We use $C$ for absolute constants and $C_a$ for constants depending only on $a$; both may vary from line to line.

\section{Extension energies and local estimates}\label{sec:local}


In this section, we establish the local energy and affine-approximation estimates needed to derive the scale recurrence (Lemma~\ref{lem:recurrence}). Since the local energy inequality~\eqref{eq:LEI} is formulated in terms of the Yang extension $\bU$ of the velocity while the dissipation $\mathcal E$ in Theorem~\ref{thm:main} involves the Caffarelli--Silvestre extension $\bW$ of $\nabla\bu$, we first recall both extensions and their basic trace and energy identities, then estimate the velocity, pressure oscillation, and
nonlocal tail on smaller cylinders.

\subsection{Extensions and suitable weak solutions}\label{subsec:solution}


\begin{definition}[Spatial extensions]\label{def:extensions}
Let $\R^4_+=\R^3\times(0,\infty)$. For $b=3-2a$ as in~\eqref{eq:E}, define the weighted Laplacian on $\R^4_+$ by
\begin{equation}\label{eq:weighted-extension-operator}
\Delta_b f=\Delta f+\partial_y^2f+\frac b y\partial_yf
=y^{-b}\bgrad\cdot(y^b\bgrad f).
\end{equation}
For $0<s<2$, define the Poisson kernel
\begin{equation}\label{eq:Poisson-kernel}
P_s(\bx,y)=\frac{\Gamma(s+3/2)}{\pi^{3/2}\Gamma(s)}
\frac{y^{2s}}{(|\bx|^2+y^2)^{s+3/2}},
\qquad (\bx,y)\in\R^4_+.
\end{equation}
For $\bv\in H^a(\R^3;\R^3)$, define
\begin{equation}\label{eq:W}
\bU_{\bv}(\bx,y)=(P_a(\cdot,y)*\bv)(\bx),\qquad (\bW_{\bv})_{ij}(\bx,y)=(P_{a-1}(\cdot,y)*\partial_{x_j}v_i)(\bx), \qquad i,j\in\{1,2,3\}.
\end{equation}
The fields $\bU_{\bv}$ and $\bW_{\bv}$ are the Yang extension of $\bv$ for $(-\Delta)^a$~\cite{Yang2013} and the Caffarelli--Silvestre extension of $\nabla\bv$ for $(-\Delta)^{a-1}$~\cite{CS}, respectively. The Yang extension $\bU_{\bv}$ satisfies
\begin{equation*}
\Delta_b^2\bU_{\bv}=0\quad\text{in }\R^4_+,
\qquad \bU_{\bv}(\cdot,0)=\bv,
\end{equation*}
\begin{equation}\label{eq:Yang-normal-trace}
y^{1-a}\partial_y\bU_{\bv}(\cdot,y)\longrightarrow0
\qquad\text{in }\mathcal D'(\R^3)\text{ as }y\downarrow0.
\end{equation}
For the normal trace, see~\cite[Theorem 2.3 and Remarks 2.4--2.5]{CDLM}. The identity $y^b\partial_y\bU_{\bv}=y^{2-a}(y^{1-a}\partial_y\bU_{\bv})$ also gives $y^b\partial_y\bU_{\bv}(\cdot,y)\to0$ in $\mathcal D'(\R^3)$ as $y\downarrow0$, as in Yang's theorem~\cite[Theorem 3.1]{Yang2013}. Each component of $\bW_{\bv}$ satisfies
\begin{equation*}
\begin{aligned}
\Delta_b(\bW_{\bv})_{ij}&=0 &&\text{in }\R^4_+,\\
(\bW_{\bv})_{ij}(\cdot,0)&=\partial_{x_j}v_i &&\text{on }\R^3.
\end{aligned}
\end{equation*}
For a time-dependent velocity, write $\bU=\bU_{\bu(t)}$ and $\bW=\bW_{\bu(t)}$ whenever $\bu(t)\in H^a(\R^3)$.
\end{definition}

For each $R>0$, both extensions $\bU_{\bv}$ and $\bW_{\bv}$  belong to $H^1(B_R\times(0,R),y^b\dd\bx\dd y)$ \cite[Theorems~1.2(i) and~3.5]{CoraMusina2022}. The unit-mass Poisson kernels form approximate identities, giving the bounds and traces
\begin{equation}\label{eq:U-trace}
\begin{aligned}
&\|\bU_{\bv}(\cdot,y)\|_{L^2(\R^3)}\le\|\bv\|_{L^2(\R^3)}
&&\text{for }y>0,\\
&\qquad\bU_{\bv}(\cdot,y)\rightarrow\bv
&&\text{strongly in }L^2(\R^3)\text{ as }y\downarrow0,
\end{aligned}
\end{equation}
\begin{equation}\label{eq:W-trace}
\begin{aligned}
&\|\bW_{\bv}(\cdot,y)\|_{L^2(\R^3)}\le\|\nabla\bv\|_{L^2(\R^3)}
&&\text{for }y>0,\\
&\qquad\bW_{\bv}(\cdot,y)\rightarrow\nabla\bv
&&\text{strongly in }L^2(\R^3)\text{ as }y\downarrow0.
\end{aligned}
\end{equation}
The spatial derivative $\nabla\bU_{\bv}=P_a*\nabla\bv$ and the gradient extension $\bW_{\bv}=P_{a-1}*\nabla\bv$ use kernels of different orders. Set $\kappa_a=\Gamma(a)/(2^{3-2a}\Gamma(2-a))$.
With the kernels normalized to have unit mass, we have
\begin{align}
\kappa_a\int_{\R^4_+}|\Delta_b\bU_{\bv}|^2y^b\dd \bx\dd y
&=\|(-\Delta)^{a/2}\bv\|_{L^2(\R^3)}^2;\label{eq:Yang-energy}\\
\frac{\kappa_a}{a-1}\int_{\R^4_+}|\bgrad \bW_{\bv}|^2y^b\dd \bx\dd y
&=\|(-\Delta)^{(a-1)/2}\nabla\bv\|_{L^2(\R^3)}^2.\label{eq:W-energy}
\end{align}
By Plancherel's theorem, the two right-hand sides of~\eqref{eq:Yang-energy} and~\eqref{eq:W-energy} both equal $\|\bv\|_{\dot H^a(\R^3)}^2$. Here $\dot H^a(\R^3)$ is the completion of $C_c^\infty(\R^3;\R^3)$ in the norm $\|\bv\|_{\dot H^a}=\|(-\Delta)^{a/2}\bv\|_{L^2}$.
For the extension orders $s=a$ and $s=a-1$, the half-space energy is half the energy of the even extension in $y$. This accounts for the constants in the energy identities from~\cite[Theorem 1.2(ii) and equations (1.1) and (1.4)]{CoraMusina2022}.

\begin{definition}[Finite-energy suitable weak solution]\label{def:suitable}
Let $\bu_0\in L^2(\R^3;\R^3)$ be divergence-free and take $0<T\le\infty$.
A pair $(\bu,\pi)$ is a finite-energy suitable weak solution of~\eqref{eq:NS} on $\R^3\times(0,T)$ with initial datum $\bu_0$ if it satisfies the following conditions.
\begin{enumerate}
\item The velocity satisfies
\begin{equation}\label{eq:solution-energy-class}
\bu\in L^\infty(0,T;L^2(\R^3))\cap L^2(0,T;\dot H^a(\R^3))
\cap C_w([0,T);L^2(\R^3)),\qquad \bu(0)=\bu_0,
\end{equation}
where $C_w$ denotes weak continuity with values in $L^2(\R^3)$.

\item The equations~\eqref{eq:NS} hold in the sense of distributions on $\R^3\times(0,T)$. For almost every $t$, the pressure is given on the whole space by
\begin{equation}\label{eq:pressure-representative}
\pi=\sum_{i,j=1}^3R_iR_j(u_i u_j).
\end{equation}
Here $R_i$ denotes the Riesz transform with Fourier multiplier $-\mathrm i\xi_i/|\bxi|$ for $\bxi\ne0$.
\item For $s=0$ and almost every $s\in(0,T)$, the energy inequality
\begin{equation}\label{eq:energy}
\frac12\|\bu(t)\|_{L^2(\R^3)}^2+
\int_s^t\|(-\Delta)^{a/2}\bu(t')\|_{L^2(\R^3)}^2\dd t'
\le\frac12\|\bu(s)\|_{L^2(\R^3)}^2
\end{equation}
holds for every $t\in(s,T)$.
\item Let $\bU$ be the Yang extension of $\bu$, defined for almost every time by~\eqref{eq:solution-energy-class}. For almost every $t\in(0,T)$ and every nonnegative $\phi\in C_c^\infty(\R^3\times[0,\infty)\times(0,T))$ with $\partial_y\phi|_{y=0}=0$, we have
\begin{equation}\label{eq:LEI}
\begin{aligned}
&\quad\frac12\int_{\R^3}|\bu(\bx,t)|^2\phi(\bx,0,t)\dd \bx
 +\kappa_a\int_{\R^4_+\times(0,t)}
 |\Delta_b\bU|^2\phi y^b\dd \bx\dd y\dd s\\
&\le\int_0^t\int_{\R^3}
 \Big(\frac{|\bu|^2}{2}\partial_s\phi
 +\big(\frac{|\bu|^2}{2}+\pi\big)\bu\cdot\nabla\phi\Big)_{y=0}
 \dd \bx\dd s\\
&\quad -\kappa_a\sum_{i=1}^3\int_{\R^4_+\times(0,t)}
 \Delta_bU_i
 \bigl(2\bgrad\phi\cdot\bgrad U_i+U_i\Delta_b\phi\bigr) y^b\dd \bx\dd y\dd s.
\end{aligned}
\end{equation}
\end{enumerate}
\end{definition}

On every finite interval $(0,S)$ with $S\le T$, \eqref{eq:solution-energy-class} implies $\bu\in L^2(0,S;H^a(\R^3))$. With the normalization in~\eqref{eq:Yang-energy}, the restriction of our solution to such an interval therefore satisfies~\cite[Definitions 2.1 and 2.7]{CDLM}. For any divergence-free $\bu_0\in L^2(\R^3)$, the global solution supplied by~\cite[Theorem 2.8]{CDLM} admits a standard weakly continuous $L^2$-representative. Indeed, testing against smooth, compactly supported divergence-free fields gives absolutely continuous scalar pairings on finite time intervals. Density and the uniform $L^2$ bound then give weak continuity, with initial trace $\bu_0$ by the weak formulation. Weak lower semicontinuity gives~\eqref{eq:energy} at every terminal time for each admissible starting time. The energy class in~\eqref{eq:solution-energy-class} ensures that
\begin{equation}\label{eq:time-slices}
\bu(t)\in H^a(\R^3),\qquad \nabla \bu(t)\in H^{a-1}(\R^3)\subset L^2(\R^3)
\quad\text{for almost every }t\in(0,T),
\end{equation}
so both $\bU$ and $\bW$ are defined for almost every time.
Integrate~\eqref{eq:W-energy} with $\bv=\bu(t)$ over $0<t<\tau<T$ and use~\eqref{eq:energy} with $s=0$. Letting $\tau\uparrow T$ and applying monotone convergence gives
\begin{equation}\label{eq:global-dissipation}
\int_{\R^4_+\times(0,T)}|\bgrad \bW|^2 y^b\dd \bx\dd y\dd t
\le\frac{a-1}{2\kappa_a}\|\bu_0\|_{L^2(\R^3)}^2<\infty.
\end{equation}

\subsection{Scale-invariant quantities and local estimates}\label{subsec:quantities}


Fix $p=(5-a)/2$. We introduce the following dimensionless quantities:\footnote{The choice of $p$ serves two purposes. The inequalities $p>1+b$ and $3p/(3-p)>4$ give the trace and affine estimates in Lemma~\ref{lem:affine-trace}. The strict inequality $p<2$ yields the positive height exponent in~\eqref{eq:dyadic-height-exponent}.}
\begin{equation}\label{eq:quantities}
\begin{aligned}
 \mathcal{A}(\bz,r)&=r^{4a-5}\esssup_{t_{\bz}-r^{2a}<t<t_{\bz}}
       \int_{B_r(\bx_{\bz})}|\bu(\bx,t)|^2\dd \bx,\\
 \mathcal{C}(\bz,r)&=r^{4a-6}\int_{Q_r(\bz)}|\bu|^3\dd \bx\dd t,\\
 \mathcal{D}(\bz,r)&=r^{4a-6}\int_{Q_r(\bz)}
       |\pi-[\pi]_{B_r(\bx_{\bz})}(t)|^{3/2}\dd \bx\dd t,\\
 \calT(\bz,r)&=r^{4a-3}\int_{t_{\bz}-r^{2a}}^{t_{\bz}}
       \sup_{\rho\ge r/4}\rho^{1-2a}\fint_{B_\rho(\bx_{\bz})}|\bu(\bx,t)|^2\dd \bx\dd t,\\
 \mathcal{Y}(\bz,r)&=\mathcal{A}(\bz,r)+\mathcal{C}(\bz,r)+\mathcal{D}(\bz,r)+\calT(\bz,r),\\
 e(\bz,r)&=r^{2a+2-2(7-2a)/p}\int_{t_{\bz}-r^{2a}}^{t_{\bz}}
       \Big(\int_{B_r(\bx_{\bz})\times(0,r)}|\bgrad \bW|^p y^b\dd \bx\dd y\Big)^{2/p}\dd t,
\end{aligned}
\end{equation}
where $[f]_{B_r(\bx_{\bz})}(t)=\fint_{B_r(\bx_{\bz})} f(\bx,t)\dd \bx$ for the spatial average over a ball ${B_r(\bx_{\bz})}$, and $Q_r(\bz)\Subset\R^3\times(0,T)$. Here, $\mathcal A$ measures the local kinetic energy, $\mathcal C$ the cubic velocity
integral, $\mathcal D$ the pressure oscillation, and $\calT$ the nonlocal velocity tail.
The quantities in~\eqref{eq:E} and~\eqref{eq:quantities} are invariant under the rescaling
\begin{equation}\label{eq:dissipative-rescaling}
\begin{aligned}
\bu_r(\bx,t)&=r^{2a-1}\bu(\bx_{\bz}+r\bx,t_{\bz}+r^{2a}t),\\
\pi_r(\bx,t)&=r^{4a-2}\pi(\bx_{\bz}+r\bx,t_{\bz}+r^{2a}t),\\
\bU_r(\bx,y,t)&=r^{2a-1}\bU(\bx_{\bz}+r\bx,ry,t_{\bz}+r^{2a}t),\\
\bW_r(\bx,y,t)&=r^{2a}\bW(\bx_{\bz}+r\bx,ry,t_{\bz}+r^{2a}t).
\end{aligned}
\end{equation}
Let us start our analysis with the following lemma, which implies that the mixed dissipation $e(\bz,r)$ can be controlled by the quadratic dissipation $\mathcal{E}(\bz,r)$, and the local quadratic integrals of the velocity and its extension can be bounded by the tail $\calT(\bz,r)$.

\begin{lemma}[Basic scale estimates]\label{lem:new-tail}
If $Q_r(\bz)\Subset\R^3\times(0,T)$, then
\begin{equation}\label{eq:new-basic-bounds}
\begin{aligned}
e(\bz,r)&\le C_a\mathcal E(\bz,r),\\
\calT(\bz,r)&\le C_a r^{4a-5}\|\bu_0\|_{L^2(\R^3)}^2,\\
r^{4a-9}\int_{Q_r^*(\bz)}|\bU|^2y^b\dd\bx\dd y\dd t&\le C_a\calT(\bz,r),\\
r^{2a-5}\int_{Q_r(\bz)}|\bu|^2\dd\bx\dd t&\le C_a\calT(\bz,r).
\end{aligned}
\end{equation}
\end{lemma}
\begin{proof}
Apply H\"older's inequality with the weight $y^b$, using $p=(5-a)/2<2$ and $\int_{B_r(\bx_{\bz})\times(0,r)}y^b\dd \bx\dd y=C_ar^{7-2a}$. This gives
\begin{equation*}
e(\bz,r)\le C_ar^{4a-5}\int_{Q_r^*(\bz)}|\bgrad \bW|^2y^b\dd \bx\dd y\dd t=C_a\mathcal{E}(\bz,r).
\end{equation*}
For almost every $t\in(0,T)$, the global energy inequality~\eqref{eq:energy} gives
\begin{equation}\label{eq:tail-integrand-bound}
\sup_{\rho\ge r/4}\rho^{1-2a}\fint_{B_\rho(\bx_{\bz})}|\bu(\bx,t)|^2\dd \bx
\le C_a r^{-2a-2}\|\bu_0\|_{L^2(\R^3)}^2.
\end{equation}
Integrating over an interval of length $r^{2a}$ gives $\calT(\bz,r)\le C_ar^{4a-5}\|\bu_0\|_{L^2(\R^3)}^2$.
To estimate $\bU$, fix $\bv\in H^a(\R^3;\R^3)$ and let $\bU_{\bv}$ be its Yang extension~\eqref{eq:W}. In the remainder of this proof,  $B_s$ denotes $B_s(\bx_{\bz})$. Since $P_a$ is nonnegative and has unit mass, Jensen's inequality and a decomposition into annuli give, for $\bx\in B_r$ and $0<y<r$,
\begin{equation}\label{eq:poisson-local-square-split}
\begin{aligned}
|\bU_{\bv}(\bx,y)|^2
&\le\int_{\R^3}P_a(\bx-\bxi,y)|\bv(\bxi)|^2\dd\bxi\\
&=\int_{B_{2r}}P_a(\bx-\bxi,y)|\bv(\bxi)|^2\dd\bxi
 +\sum_{k\ge1}\int_{B_{2^{k+1}r}\setminus B_{2^kr}}
 P_a(\bx-\bxi,y)|\bv(\bxi)|^2\dd\bxi\\
&\le\bigl[P_a(\cdot,y)*(\ind_{B_{2r}}|\bv|^2)\bigr](\bx)
 +C_a y^{2a}\sum_{k\ge1}(2^kr)^{-3-2a}
 \int_{B_{2^{k+1}r}}|\bv(\bxi)|^2\dd\bxi.
\end{aligned}
\end{equation}
The last step uses~\eqref{eq:Poisson-kernel} and $|\bx-\bxi|\ge2^{k-1}r$ on the $k$th annulus. For $s\ge r/4$, we have
\begin{equation}\label{eq:ball-mass-from-tail-supremum}
\int_{B_s}|\bv|^2\dd \bx
\le Cs^{2a+2}\sup_{\rho\ge r/4}\rho^{1-2a}
\fint_{B_\rho}|\bv|^2\dd \bx.
\end{equation}
For the first term in~\eqref{eq:poisson-local-square-split}, Young's inequality
bounds the spatial integral by $\int_{B_{2r}}|\bv|^2\dd\bx$.
For the annular terms, integration in $\bx$ and $y$ gives a factor
$|B_r|\int_0^r y^{2a+b}\dd y=C r^7$. Applying~\eqref{eq:ball-mass-from-tail-supremum}
at $s=2r$ and $s=2^{k+1}r$ then gives
\begin{equation}\label{eq:local-U-L2-bound}
\begin{aligned}
\int_{B_r\times(0,r)}|\bU_{\bv}|^2 y^b\dd \bx\dd y
&\le C_ar^{4-2a}\int_{B_{2r}}|\bv|^2\dd \bx
 +C_ar^7\sum_{k\ge1}(2^kr)^{-3-2a}\int_{B_{2^{k+1}r}}|\bv|^2\dd \bx\\
&\le C_ar^6\Bigl(1+\sum_{k\ge1}2^{-k}\Bigr)
 \sup_{\rho\ge r/4}\rho^{1-2a}\fint_{B_\rho}|\bv|^2\dd \bx\\
&\le C_ar^6\sup_{\rho\ge r/4}\rho^{1-2a}\fint_{B_\rho}|\bv|^2\dd \bx.
\end{aligned}
\end{equation}
Apply~\eqref{eq:local-U-L2-bound} to $\bv=\bu(t)$ at the times
in~\eqref{eq:time-slices}. Integrating in time and multiplying by $r^{4a-9}$
gives the third bound in~\eqref{eq:new-basic-bounds}, since
$r^{4a-9}r^6=r^{4a-3}$. Taking $\rho=r$ in the tail supremum gives the last bound, $r^{2a-5}\int_{Q_r(\bz)}|\bu|^2\dd \bx\dd t\le C\calT(\bz,r)$.
\end{proof}

\begin{lemma}[Scale comparison and continuity]\label{lem:parameter-properties}
Let $K\Subset\R^3\times(0,T)$ be compact and fix $R>0$ such that
$Q_R(\bz)\Subset\R^3\times(0,T)$ for all $\bz\in K$. Then
\begin{equation}\label{eq:fixed-scale-uniform-bound}
\sup_{\bz\in K}\mathcal{Y}(\bz,R)<\infty.
\end{equation}
For every $Q_r(\bz)\Subset\R^3\times(0,T)$,
\begin{equation}\label{eq:sym-scale-comparison}
\mathcal{Y}(\bz,\lambda r)\le C_a\lambda^{-(5-2a)}\mathcal{Y}(\bz,r),
\qquad 0<\lambda\le1.
\end{equation}
For each fixed $r>0$, the function $\mathcal{E}(\cdot,r)$ is continuous on
$\{\bz:[t_{\bz}-r^{2a},t_{\bz}]\subset(0,T)\}$.
\end{lemma}
\begin{proof}
\emph{Fixed radius.} For almost every $t\in(0,T)$, interpolation and Sobolev embedding give the velocity bound; the pressure bound follows from~\eqref{eq:pressure-representative} and the boundedness of $R_iR_j$ on $L^{3/2}(\R^3)$, namely,
\begin{equation*}
\begin{aligned}
\|\bu(t)\|_{L^3(\R^3)}
&\le C_a\|\bu(t)\|_{L^2(\R^3)}^{1-1/(2a)}
 \|(-\Delta)^{a/2}\bu(t)\|_{L^2(\R^3)}^{1/(2a)},\\
\|\pi(t)\|_{L^{3/2}(\R^3)}
&\le C\|\bu(t)\|_{L^3(\R^3)}^2.
\end{aligned}
\end{equation*}
Raise the first estimate to the power $4a$ and the second to the power $2a$, then integrate in time.
 Applying~\eqref{eq:energy} with $s=0$ and letting the terminal time tend to $T$ gives
\begin{equation}\label{eq:spacetime-integrability}
\begin{aligned}
&\int_0^T\bigl(\|\bu(t)\|_{L^3(\R^3)}^{4a}+\|\pi(t)\|_{L^{3/2}(\R^3)}^{2a}\bigr)\dd t\\
\le& C_a\|\bu_0\|_{L^2(\R^3)}^{4a-2}
 \int_0^T\|(-\Delta)^{a/2}\bu(t)\|_{L^2(\R^3)}^2\dd t
 \le C_a\|\bu_0\|_{L^2(\R^3)}^{4a}.
\end{aligned}
\end{equation}
For $\bz\in K$, set $B=B_R(\bx_{\bz})$. The triangle inequality and Jensen's inequality give
\[
\|\pi(t)-[\pi]_B(t)\|_{L^{3/2}(B)}
\le\|\pi(t)\|_{L^{3/2}(B)}+|B|^{2/3}|[\pi]_B(t)|
\le2\|\pi(t)\|_{L^{3/2}(B)}.
\]
The whole-space bounds in~\eqref{eq:spacetime-integrability} and
H\"older's inequality on an interval of length $R^{2a}$ contribute the factor
$R^{4a-6}(R^{2a})^{1-3/(4a)}=R^{6a-15/2}$. Consequently,
\begin{equation}\label{eq:fixed-radius-CD-bound}
\begin{aligned}
\mathcal{C}(\bz,R)+\mathcal{D}(\bz,R)
&\le CR^{6a-15/2}
\Big(\int_0^T\bigl(\|\bu(t)\|_{L^3(\R^3)}^{4a}
+\|\pi(t)\|_{L^{3/2}(\R^3)}^{2a}\bigr)\dd t\Big)^{3/(4a)}
\\
&\le C_a R^{6a-15/2}\|\bu_0\|_{L^2(\R^3)}^3.
\end{aligned}
\end{equation}
For the other two terms, using \eqref{eq:energy} with $s=0$ and the tail bound~\eqref{eq:new-basic-bounds} of Lemma~\ref{lem:new-tail}, we obtain
\begin{equation}\label{eq:fixed-radius-AT-bound}
\mathcal{A}(\bz,R)\le R^{4a-5}\|\bu_0\|_{L^2(\R^3)}^2,
\qquad
\calT(\bz,R)\le C_aR^{4a-5}\|\bu_0\|_{L^2(\R^3)}^2.
\end{equation}
Combining~\eqref{eq:spacetime-integrability}, \eqref{eq:fixed-radius-CD-bound}, and~\eqref{eq:fixed-radius-AT-bound} gives~\eqref{eq:fixed-scale-uniform-bound}.
\smallbreak

\emph{Concentric scales.} Let $0<\lambda\le1$ and write $B_s=B_s(\bx_{\bz})$. Applying the triangle inequality and Jensen's inequality to $\pi-[\pi]_{B_r}$ on $B_{\lambda r}$ gives
\[
\|\pi-[\pi]_{B_{\lambda r}}\|_{L^{3/2}(B_{\lambda r})}
\le 2\|\pi-[\pi]_{B_r}\|_{L^{3/2}(B_{\lambda r})}
\le 2\|\pi-[\pi]_{B_r}\|_{L^{3/2}(B_r)}.
\]
The inclusion $Q_{\lambda r}(\bz)\subset Q_r(\bz)$ and the normalizations in~\eqref{eq:quantities} now yield
\begin{equation}\label{eq:scale-comparison-ACD}
\begin{aligned}
\mathcal A(\bz,\lambda r)&\le\lambda^{4a-5}\mathcal A(\bz,r),\\
\mathcal C(\bz,\lambda r)&\le\lambda^{4a-6}\mathcal C(\bz,r),\\
\mathcal D(\bz,\lambda r)&\le2^{3/2}\lambda^{4a-6}\mathcal D(\bz,r).
\end{aligned}
\end{equation}
For the tail, write $\rho=\lambda L$ with $L\ge r/4$. Since $B_\rho\subset B_L$ and $|B_L|/|B_\rho|=\lambda^{-3}$,
\begin{equation*}
\rho^{1-2a}\fint_{B_\rho}|\bu|^2\dd \bx
\le\lambda^{-(2a+2)}L^{1-2a}\fint_{B_L}|\bu|^2\dd \bx\,.
\end{equation*}
Taking the supremum over $L\ge r/4$ and enlarging the time interval, we obtain after normalization
\begin{equation}\label{eq:scale-comparison-tail}
\calT(\bz,\lambda r)\le\lambda^{4a-3}\lambda^{-(2a+2)}\calT(\bz,r)
=\lambda^{2a-5}\calT(\bz,r).
\end{equation}
Since $4a-5$ and $4a-6$ are both at least $2a-5$, adding the four bounds in~\eqref{eq:scale-comparison-ACD} and~\eqref{eq:scale-comparison-tail} proves~\eqref{eq:sym-scale-comparison}.
\smallbreak

\emph{Continuity in the center.} Fix $r>0$. As $\bz_j\to \bz$ in $d_a$, the indicators of $Q_r^*(\bz_j)$ converge pointwise to that of $Q_r^*(\bz)$ off its Lebesgue-null boundary. The bound~\eqref{eq:global-dissipation} permits dominated convergence, so $\mathcal E(\bz_j,r)\to\mathcal E(\bz,r)$ as $j\to\infty$.
\end{proof}


Having established the basic tail and continuity properties of the scale-invariant quantities, let us now turn to the core local estimate relating the two extensions $\bU$ and $\bW$. By introducing a spatial cutoff, we bound the local energy of $\bgrad\bW$ in terms of $\Delta_b\bU$ on a larger region plus the velocity tail.

\begin{lemma}[Local comparison of extension energies]\label{lem:spatial-extension-comparison}
There is a constant $C_a>0$ depending only on $a$ such that for every $\bv\in H^a(\R^3;\R^3)$, every $\bx_0\in\R^3$, and every $r>0$, the extensions in Definition~\ref{def:extensions} satisfy
\begin{equation}\label{eq:spatial-extension-comparison}
\begin{aligned}
&\int_{B_{r/4}(\bx_0)\times(0,r/4)}|\bgrad \bW_{\bv}|^2 y^b\dd \bx\dd y\\
\le& C_a\int_{B_{3r/4}(\bx_0)\times(0,3r/4)}
 |\Delta_b\bU_{\bv}|^2 y^b\dd \bx\dd y
 +C_ar^2\sup_{\rho\ge r/4}\rho^{1-2a}\fint_{B_\rho(\bx_0)}|\bv|^2\dd \bx.
\end{aligned}
\end{equation}
\end{lemma}
\begin{proof}
By translation and scaling we may take $\bx_0=0$ and $r=1$. Indeed, for $\bv_r(\bX)=\bv(\bx_0+r\bX)$, the formulas~\eqref{eq:W} give
\[
\bU_{\bv_r}(\bX,Y)=\bU_{\bv}(\bx_0+r\bX,rY),\qquad
\bW_{\bv_r}(\bX,Y)=r\bW_{\bv}(\bx_0+r\bX,rY).
\]
Since $b=3-2a$, the change of variables multiplies both extension energies by $r^{2a-3}$ and the tail by $r^{2a-1}$. Thus the tail acquires the factor $r^2$ when we restore the original radius. At unit scale, we again write $\bv$ for the datum. Fix $\chi\in C_c^\infty(B_{5/8})$ with $0\le\chi\le1$ and $\chi=1$ on $B_{1/2}$.
Both $\chi\bv$ and $(1-\chi)\bv$ belong to $H^a(\R^3;\R^3)$. By linearity in~\eqref{eq:W},
\begin{equation}\label{eq:W-cutoff-decomposition}
\bW_{\bv}=\bW_{\chi \bv}+\bW_{(1-\chi)\bv}.
\end{equation}

\textbf{Step 1. A comparison function for $\bU_{\chi \bv}$.} Choose a smooth cutoff $\eta$ on $[0,\infty)$ that is equal to $1$ for $0\le y\le1/2$ and supported in $y<5/8$. Set $\bF=\chi(\bx)\eta(y)\bU_{\bv}$.
Since $\eta(y)=1$ for $0<y<1/2$, the traces in~\eqref{eq:U-trace} and~\eqref{eq:Yang-normal-trace} give
\begin{equation}\label{eq:cutoff-traces}
\begin{aligned}
&\bF(\cdot,y)\longrightarrow\chi\bv
&&\text{strongly in }L^2(\R^3)\text{ as }y\downarrow0,\\
&y^{1-a}\partial_y\bF(\cdot,y)
=\chi\,y^{1-a}\partial_y\bU_{\bv}(\cdot,y)\longrightarrow0
&&\text{in }\mathcal D'(\R^3)\text{ as }y\downarrow0.
\end{aligned}
\end{equation}
The product rule for~\eqref{eq:weighted-extension-operator} gives
\begin{equation}\label{eq:cutoff-laplacian-identity}
\Delta_b\bF
=\chi\eta\,\Delta_b\bU_{\bv}
 +2\bgrad(\chi\eta)\cdot\bgrad \bU_{\bv}
 +\bU_{\bv}\Delta_b(\chi\eta).
\end{equation}
The cutoff $\eta$ is constant near $y=0$, so $\chi\eta$, $\bgrad(\chi\eta)$, and $\Delta_b(\chi\eta)$ are uniformly bounded. The energy identity~\eqref{eq:Yang-energy} gives $\chi\eta\Delta_b\bU_{\bv}\in L^2(\R^4_+,y^b\dd \bx\dd y)$. The local weighted $L^2$ regularity of $\bU_{\bv}$ and compact support of the cutoffs give $\bU_{\bv}\Delta_b(\chi\eta)\in L^2(\R^4_+,y^b\dd \bx\dd y)$. It remains to bound the first-derivative term in~\eqref{eq:cutoff-laplacian-identity}.
\smallbreak

Fix $\psi\in C_c^\infty(\R^4)$ supported in $B_{3/4}\times(-3/4,3/4)$, equal to $1$ on $B_{5/8}\times[-5/8,5/8]$, with $0\le\psi\le1$ and $\|\bgrad\psi\|_{L^\infty(\R^4)}\le C$ for a numerical constant $C$. Applying the weighted Caccioppoli inequality~\cite[Lemma 3.3, equation (3.7)]{CDLM} with its small parameter set to $1/2$ and with cutoff $\psi$ to each component of $\bU_{\bv}$ and Summing gives
\begin{equation}\label{eq:cutoff-gradient-bound}
\int_{B_{5/8}\times(0,5/8)}|\bgrad \bU_{\bv}|^2 y^b\dd \bx\dd y
\le C_a\int_{B_{3/4}\times(0,3/4)}(|\Delta_b\bU_{\bv}|^2+|\bU_{\bv}|^2) y^b\dd \bx\dd y.
\end{equation}
The product rule~\eqref{eq:cutoff-laplacian-identity}, boundedness of the cutoff coefficients, and~\eqref{eq:cutoff-gradient-bound} now yield
\begin{equation}\label{eq:cutoff-energy-bound}
\begin{aligned}
\int_{\R^4_+}|\Delta_b\bF|^2 y^b\dd \bx\dd y&\le C_a\int_{B_{5/8}\times(0,5/8)}
 (|\Delta_b\bU_{\bv}|^2+|\bgrad \bU_{\bv}|^2+|\bU_{\bv}|^2) y^b\dd \bx\dd y\\
&\le C_a\int_{B_{3/4}\times(0,3/4)}
 (|\Delta_b\bU_{\bv}|^2+|\bU_{\bv}|^2) y^b\dd \bx\dd y<\infty.
\end{aligned}
\end{equation}
Extend $\bU_{\bv}$ and $\eta$ evenly across $y=0$ to $\R^4$. By~\cite[Theorem 1.2(i)]{CoraMusina2022}, there is a sequence of smooth, compactly supported even functions $\bU_j$ such that $\Delta_b(\bU_j-\bU_{\bv})\to0$ strongly in $L^2(\R^4,|y|^b)$ as $j\to\infty$. The norm equivalence in~\cite[equation (3.2) and Theorem 3.5]{CoraMusina2022} also gives $\bU_j\to\bU_{\bv}$ strongly in $H^1_{\mathrm{loc}}(\R^4,|y|^b)$ as $j\to\infty$. The product rule~\eqref{eq:cutoff-laplacian-identity} applied to $\bU_j-\bU_{\bv}$ then gives $\Delta_b(\chi\eta\bU_j-\bF)\to0$ strongly in $L^2(\R^4,|y|^b)$ as $j\to\infty$. Using the boundary trace in~\eqref{eq:cutoff-traces} and~\cite[Theorem 3.8]{CoraMusina2022}, the continuous trace satisfies $\operatorname{Tr}\bF=\chi\bv$, because $\eta(0)=1$ and $\operatorname{Tr}\bU_{\bv}=\bv$. Hence $\bF$ is an admissible competitor for $\bU_{\chi\bv}$.
\smallbreak

Applying the minimizing property of $\bU_{\chi \bv}$ to this competitor with trace $\chi\bv$, as in~\cite[Theorem 1.2(iii)]{CoraMusina2022}, and using~\eqref{eq:Yang-energy}--\eqref{eq:W-energy} and~\eqref{eq:cutoff-energy-bound}, we obtain
\begin{equation}\label{eq:near-W-bound}
\begin{aligned}
&\quad\int_{B_{1/4}\times(0,1/4)}|\bgrad \bW_{\chi \bv}|^2 y^b\dd \bx\dd y\le\int_{\R^4_+}|\bgrad \bW_{\chi \bv}|^2 y^b\dd \bx\dd y
 =\frac{a-1}{\kappa_a}\|\chi \bv\|_{\dot H^a(\R^3)}^2\\
&=(a-1)\int_{\R^4_+}|\Delta_b\bU_{\chi \bv}|^2 y^b\dd \bx\dd y\le(a-1)\int_{\R^4_+}|\Delta_b\bF|^2 y^b\dd \bx\dd y\\
&\le C_a\int_{B_{3/4}\times(0,3/4)}
 (|\Delta_b\bU_{\bv}|^2+|\bU_{\bv}|^2) y^b\dd \bx\dd y.
\end{aligned}
\end{equation}

\textbf{Step 2. The far-field contribution.}
Integrate by parts in~\eqref{eq:W} of Definition~\ref{def:extensions} to exploit the decay of the differentiated Poisson kernel outside the cutoff, namely,
\begin{equation}\label{eq:far-W-convolution-identity}
\bigl(\bW_{(1-\chi)\bv}\bigr)_{ij}
=\partial_{x_j}P_{a-1}(\cdot,y)*((1-\chi)v_i),
\qquad 1\le i,j\le3.
\end{equation}
The datum $(1-\chi)\bv$ vanishes on $B_{1/2}$. If $\bx\in B_{1/4}$, $0<y<1/4$, and $R\le|\bxi|<2R$ with $R\ge1/2$, then $|\bx-\bxi|\ge|\bxi|/2$. Differentiating~\eqref{eq:Poisson-kernel} gives
\begin{equation}\label{eq:far-field-kernel-bound}
|\bgrad\nabla P_{a-1}(\bx-\bxi,y)|
\le C_a y^{2a-3}R^{-2a-2}.
\end{equation}
Differentiate~\eqref{eq:far-W-convolution-identity} in $(\bx,y)$ and split the convolution into the annuli $2^{j-1}\le|\bxi|<2^j$ for $j\ge0$. The kernel bound~\eqref{eq:far-field-kernel-bound} and Cauchy--Schwarz reduce each annular integral to the $L^2$ mass on the enclosing ball. Estimating that mass by~\eqref{eq:ball-mass-from-tail-supremum} from the proof of Lemma~\ref{lem:new-tail}, with $\bx_{\bz}=0$, $r=1$, and $s=2^j$, it follows that 
\begin{equation}\label{eq:far-field-gradient-bound}
\begin{aligned}
|\bgrad \bW_{(1-\chi)\bv}(\bx,y)|&\le C_a y^{2a-3}\sum_{j\ge0}2^{-(j-1)(2a+2)}
 |B_{2^j}|^{1/2}\left(\int_{B_{2^j}}|\bv(\bxi)|^2\dd\bxi\right)^{1/2}\\
&\le C_a y^{2a-3}\sum_{j\ge0}2^{(j-1)(1/2-a)}
 \left(\sup_{\rho\ge1/4}\rho^{1-2a}\fint_{B_\rho}|\bv|^2\dd \bx\right)^{1/2}\\
&\le C_a y^{2a-3}
 \left(\sup_{\rho\ge1/4}\rho^{1-2a}\fint_{B_\rho}|\bv|^2\dd \bx\right)^{1/2}.
\end{aligned}
\end{equation}
When $a>1$, both the series in~\eqref{eq:far-field-gradient-bound} and the height integral $\int_0^{1/4}y^{2a-3}\dd y$ converge. Squaring~\eqref{eq:far-field-gradient-bound} and integrating with weight $y^b$ gives
\begin{equation}\label{eq:far-W-bound}
\int_{B_{1/4}\times(0,1/4)}|\bgrad \bW_{(1-\chi)\bv}|^2 y^b\dd \bx\dd y
\le C_a\sup_{\rho\ge1/4}\rho^{1-2a}\fint_{B_\rho}|\bv|^2\dd \bx.
\end{equation}
\textbf{Step 3. Combining the two contributions.}
By~\eqref{eq:W-cutoff-decomposition}, we have $|\bgrad \bW_{\bv}|^2\le2|\bgrad \bW_{\chi \bv}|^2+2|\bgrad \bW_{(1-\chi)\bv}|^2$.
Add~\eqref{eq:near-W-bound} and~\eqref{eq:far-W-bound}, extending the remaining $|\bU_{\bv}|^2$ integral to $B_1\times(0,1)$. Then~\eqref{eq:local-U-L2-bound} from the proof of Lemma~\ref{lem:new-tail} with $r=1$ proves the unit-scale estimate. 
Rescaling back yields \eqref{eq:spatial-extension-comparison} for general $\bx_0$ and $r>0$.
\end{proof}

Integrating the spatial comparison in time transfers the local energy bound for $\Delta_b\bU$ to the dissipation $\mathcal E$ on a smaller cylinder,  yielding the following local energy estimates.

\begin{lemma}[Local energy estimate]\label{lem:sym-energy-W}
If $Q_r(\bz)\Subset\R^3\times(0,T)$, then
\begin{equation}\label{eq:sym-local-energy}
 \mathcal{A}(\bz,r/2)+r^{4a-5}\int_{Q_{3r/4}^*(\bz)}
          |\Delta_b\bU|^2 y^b\dd \bx\dd y\dd t
 \le C_a\bigl(\mathcal{C}(\bz,r)+\mathcal{D}(\bz,r)+\calT(\bz,r)\bigr),
\end{equation}
and
\begin{equation}\label{eq:local-W-energy}
 \mathcal{A}(\bz,r/2)+\mathcal{E}(\bz,r/4)\le C_a\bigl(\mathcal{C}(\bz,r)+\mathcal{D}(\bz,r)+\calT(\bz,r)\bigr).
\end{equation}
\end{lemma}

\begin{proof}
Rescale to $Q_1$ by~\eqref{eq:dissipative-rescaling} and suppress the center. Jensen's inequality gives
\[
|[\pi]_{B_1}(t)|\le |B_1|^{-2/3}\|\pi(t)\|_{L^{3/2}(B_1)}.
\]
By~\eqref{eq:spacetime-integrability} and H\"older's inequality in time, $[\pi]_{B_1}\in L^1(-1,0)$. Since $\bu$ is divergence-free, for every $\phi\in C_c^\infty(\R^3)$, we have 
\( \int_{\R^3}\bu\cdot\nabla\phi \dd\bx=0 \). Therefore, replacing the pressure by $\pi-[\pi]_{B_1}(t)$ leaves the local energy inequality~\eqref{eq:LEI} valid~\cite[Lemma 3.1]{CDLM}. Applying \cite[Lemma 3.2, equation (3.6)]{CDLM}
with zero velocity shift ($M=0$), unit radius ($L=1$), and zero force ($f=0$) gives
\begin{equation}\label{eq:unit-local-energy}
\begin{aligned}
&\quad\esssup_{-(3/4)^{2a}<t<0}\int_{B_{3/4}}|\bu(\bx,t)|^2\dd \bx
 +\int_{Q_{3/4}^*}|\Delta_b\bU|^2 y^b\dd \bx\dd y\dd t\\
&\le C_a\int_{Q_1}
 \bigl(|\bu|^2+|\bu|^3+|\pi-[\pi]_{B_1}(t)|\,|\bu|\bigr)\dd \bx\dd t
 +C_a\int_{Q_1^*}|\bU|^2 y^b\dd \bx\dd y\dd t.
\end{aligned}
\end{equation}
The definition of $\mathcal{A}$ in~\eqref{eq:quantities} and the inclusion $Q_{1/2}\subset Q_{3/4}$ give
\begin{equation}\label{eq:unit-A-comparison}
\mathcal{A}(1/2)\le C_a\esssup_{-(3/4)^{2a}<t<0}\int_{B_{3/4}}|\bu(\bx,t)|^2\dd \bx.
\end{equation}
To bound the quadratic terms in~\eqref{eq:unit-local-energy}, use the bounds for $\bU$ and $\bu$ in~\eqref{eq:new-basic-bounds} in Lemma~\ref{lem:new-tail}, with $r=1$. This gives
\begin{equation}\label{eq:unit-quadratic-control}
\int_{Q_1^*}|\bU|^2y^b\dd \bx\dd y\dd t
+\int_{Q_1}|\bu|^2\dd \bx\dd t\le C_a\calT(1).
\end{equation}
By H\"older's and Young's inequalities and the definitions of $\mathcal{C},\mathcal{D}$ in~\eqref{eq:quantities},
\begin{equation}\label{eq:unit-pressure-product-control}
\int_{Q_1}|\pi-[\pi]_{B_1}(t)|\,|\bu|\dd \bx\dd t
\le \mathcal{D}(1)^{2/3}\mathcal{C}(1)^{1/3}\le\tfrac23\mathcal{D}(1)+\tfrac13\mathcal{C}(1).
\end{equation}
Inserting~\eqref{eq:unit-quadratic-control} and~\eqref{eq:unit-pressure-product-control} into~\eqref{eq:unit-local-energy} and using~\eqref{eq:unit-A-comparison} proves~\eqref{eq:sym-local-energy} at the unit scale.
\smallbreak

To bound the gradient extension, apply~\eqref{eq:spatial-extension-comparison} from Lemma~\ref{lem:spatial-extension-comparison} with $\bv=\bu(t)$, $\bx_0=0$, and $r=1$ at each admissible time. Integrate over $(-(1/4)^{2a},0)$. From the inclusions
$(-(1/4)^{2a},0)\subset(-(3/4)^{2a},0)\subset(-1,0)$, the bound~\eqref{eq:sym-local-energy}, and the definition of $\calT$ in~\eqref{eq:quantities}, we obtain
\begin{equation*}
\mathcal{E}(1/4)\le C_a\int_{Q_{3/4}^*}|\Delta_b\bU|^2 y^b\dd \bx\dd y\dd t+C_a\calT(1)
\le C_a\bigl(\mathcal{C}(1)+\mathcal{D}(1)+\calT(1)\bigr).
\end{equation*}
Adding the bound for $\mathcal{A}(1/2)$ and rescaling gives~\eqref{eq:local-W-energy}.
\end{proof}

\subsection{Scale estimates via affine approximation}\label{subsec:trace}

The local energy estimate~\eqref{eq:local-W-energy} controls the kinetic energy $\mathcal A$ and the dissipation $\mathcal E$ by $\mathcal C+\mathcal D+\calT$. To close the recurrence across scales, we in turn need decay estimates for $\mathcal C$, $\calT$, and $\mathcal D$ on smaller cylinders. We achieve this by subtracting the following $L^2$-best affine approximation of the velocity
\cite[Section~3, p.~742]{DM2004}. 

\begin{lemma}[Best affine approximation]\label{prop:affine-projection}
Let $B=B_r(\bx_0)$ with $\bx_0\in\R^3$ and $r>0$. For $\bfv\in L^2(B;\R^3)$, the $L^2(B)$-orthogonal projection $\Pi_B\bfv$ onto the affine vector fields is given by
\begin{equation}\label{eq:affine-projection-formula}
\Pi_B\bfv(\bx)=[\bfv]_B
+\frac5{r^2}\sum_{j=1}^3
\left(\fint_B \bfv(\bxi)(\xi_j-x_{0,j})\dd\bxi\right)(x_j-x_{0,j}).
\end{equation}
For $2\le q\le\infty$ and $\bfv\in L^q(B;\R^3)$,
\begin{align}
&\|\bfv-\Pi_B\bfv\|_{L^2(B)}\le\|\bfv\|_{L^2(B)};\label{eq:projection-L2}\\*
&\|\Pi_B\bfv\|_{L^\infty(B)}+r\|\nabla\Pi_B\bfv\|_{L^\infty(B)}
 \le Cr^{-3/q}\|\bfv\|_{L^q(B)}.\label{eq:projection-Linfty}
\end{align}
Moreover,
\begin{equation}\label{eq:projection-Lq}
\|\bfv-\Pi_B\bfv\|_{L^q(B)}\le C\|\bfv\|_{L^q(B)}.
\end{equation}
The constant $C$ is independent of $\bx_0$, $r$, and $q$.
\end{lemma}

\begin{proof}
By symmetry, $1,x_1-x_{0,1},x_2-x_{0,2},x_3-x_{0,3}$ form an orthogonal basis of the scalar affine functions in $L^2(B)$. The identity $\fint_B(\xi_i-x_{0,i})(\xi_j-x_{0,j})\dd\bxi=r^2\delta_{ij}/5$ gives~\eqref{eq:affine-projection-formula}. Orthogonality yields~\eqref{eq:projection-L2}, and H\"older's inequality applied to~\eqref{eq:affine-projection-formula} yields~\eqref{eq:projection-Linfty}. In particular,
\[
\|\Pi_B\bfv\|_{L^q(B)}
\le |B|^{1/q}\|\Pi_B\bfv\|_{L^\infty(B)}
\le C\|\bfv\|_{L^q(B)}.
\]
The triangle inequality then yields~\eqref{eq:projection-Lq}.
\end{proof}

A trace estimate for $\nabla\bu$ and the Sobolev--Poincar\'e inequality control the affine remainder in $L^4(B)$. We use the Sobolev and Poincar\'e inequalities on balls in the form given in \cite[Chapter~9, Comment~3.A, pp.~312--313, and Corollary~9.14]{Brezis}.

\begin{lemma}[Gradient trace and affine remainder]\label{lem:affine-trace}
Let $\bu\in H^a(\R^3;\R^3)$. Set $\bW=\bW_{\bu}$ and $p=(5-a)/2$. For $B=B_r(\bx_0)$ with $\bx_0\in\R^3$ and $r>0$, let $\Pi_B$ be the projection from Lemma~\ref{prop:affine-projection}. Then
\begin{equation}\label{eq:gradient-trace}
\|\nabla \bu-[\nabla \bu]_B\|_{L^p(B)}^p
\le C_a r^{p+2a-4}\int_{B\times(0,r)}|\bgrad \bW|^p y^b\dd \bx\dd y,
\end{equation}
and
\begin{equation}\label{eq:affine-L4}
\|\bu-\Pi_B\bu\|_{L^4(B)}^2
\le C_a r^{11/2-2(7-2a)/p}
\Big(\int_{B\times(0,r)}|\bgrad \bW|^p y^b\dd \bx\dd y\Big)^{2/p}.
\end{equation}
The constant $C_a$ depends only on $a$.
\end{lemma}

\begin{proof}
Translate and rescale to the unit ball. For $\bu_r(\bX)=\bu(\bx_0+r\bX)$, we have
\[
\bW_{\bu_r}(\bX,Y)=r\bW_{\bu}(\bx_0+r\bX,rY),\qquad
\Pi_{B_1}\bu_r(\bX)=(\Pi_B\bu)(\bx_0+r\bX).
\]
Write $\bu,\bW$ for the rescaled fields and set $\Pi=\Pi_{B_1}$.
\smallbreak

On $B_1\times(0,1)$, the energy identity~\eqref{eq:W-energy} and $p<2$ give $\bgrad \bW\in L^p(B_1\times(0,1),y^b\dd \bx\dd y)$. Since
\[
p-1-b=\frac{3(a-1)}2>0,
\]
we have $p>b+1$ and $y^{-b/(p-1)}\in L^1(0,1)$. The weighted H\"older inequality therefore gives
\begin{equation}\label{eq:vertical-trace}
\int_0^1\|\bgrad \bW(\cdot,y)\|_{L^p(B_1)}\dd y
\le C_a\Big(\int_{B_1\times(0,1)}|\bgrad \bW|^p y^b\dd \bx\dd y\Big)^{1/p}.
\end{equation}
By~\eqref{eq:W-trace} and $p<2$, we have $\bW(\cdot,\delta)\to\nabla\bu$ strongly in $L^p(B_1)$ as $\delta\downarrow0$. The extension is smooth for positive heights. For fixed $0<y<1$, apply the fundamental theorem of calculus and Minkowski's inequality on $[\delta,y]$ for $0<\delta<y$, then let $\delta\downarrow0$ to obtain
\begin{equation}\label{eq:vertical-difference}
\|\bW(\cdot,y)-\nabla \bu\|_{L^p(B_1)}
\le\int_0^y\|\partial_y \bW(\cdot,s)\|_{L^p(B_1)}\dd s,\qquad 0<y<1.
\end{equation}
The boundary oscillation is controlled by the vertical difference in~\eqref{eq:vertical-difference} and by the spatial oscillation at height $y$, to which we apply Poincar\'e's inequality. By the triangle inequality and boundedness of averaging, for almost every $y\in(0,1)$,
\begin{align*}
\|\nabla \bu-[\nabla \bu]_{B_1}\|_{L^p(B_1)}
&\le\|\nabla \bu-\bW(\cdot,y)\|_{L^p(B_1)}
 +\|\bW(\cdot,y)-[\bW(\cdot,y)]_{B_1}\|_{L^p(B_1)}\\
&\quad{}+\|[\bW(\cdot,y)]_{B_1}-[\nabla \bu]_{B_1}\|_{L^p(B_1)}\\
&\le2\|\bW(\cdot,y)-\nabla \bu\|_{L^p(B_1)}
 +C\|\nabla\bW(\cdot,y)\|_{L^p(B_1)}\,.
\end{align*}
Integrate over $0<y<1$ and use~\eqref{eq:vertical-difference} and Tonelli's theorem to obtain
\begin{align*}
\|\nabla \bu-[\nabla \bu]_{B_1}\|_{L^p(B_1)}
&\le2\int_0^1(1-s)\|\partial_y\bW(\cdot,s)\|_{L^p(B_1)}\dd s
 +C\int_0^1\|\nabla\bW(\cdot,y)\|_{L^p(B_1)}\dd y\\
&\le C\int_0^1\|\bgrad \bW(\cdot,y)\|_{L^p(B_1)}\dd y\,.
\end{align*}
The weighted bound~\eqref{eq:vertical-trace}, followed by raising to the $p$th power, proves~\eqref{eq:gradient-trace} at unit scale.
\smallbreak

To prove~\eqref{eq:affine-L4}, set $\bfv=\bu-[\bu]_{B_1}-[\nabla \bu]_{B_1}\bx$. Then $\bfv\in W^{1,p}(B_1)$ and $\nabla\bfv=\nabla\bu-[\nabla\bu]_{B_1}$.
Since $p^*=3p/(3-p)>4$ and $[\bfv]_{B_1}=0$, H\"older's inequality and the Sobolev--Poincar\'e inequality give
\[
\|\bfv\|_{L^4(B_1)}
\le C_a\|\bfv\|_{L^{p^*}(B_1)}
\le C_a\|\nabla\bfv\|_{L^p(B_1)}.
\]
The projection $\Pi$ fixes affine fields, so $\bu-\Pi \bu=\bfv-\Pi \bfv$. Apply~\eqref{eq:projection-Lq} from Lemma~\ref{prop:affine-projection} with $B=B_1$ and $q=4$ to get
\begin{equation}\label{eq:affine-remainder-gradient}
\|\bu-\Pi \bu\|_{L^4(B_1)}
=\|\bfv-\Pi \bfv\|_{L^4(B_1)}
\le C\|\bfv\|_{L^4(B_1)}
\le C_a\|\nabla \bu-[\nabla \bu]_{B_1}\|_{L^p(B_1)}.
\end{equation}
The unit-scale bound~\eqref{eq:gradient-trace} in~\eqref{eq:affine-remainder-gradient} gives~\eqref{eq:affine-L4} after squaring. Under the change of variables, the extension integral, the $L^p$-gradient norm to the $p$th power, and the squared $L^4$ affine norm acquire the factors $r^{2p-(7-2a)}$, $r^{p-3}$, and $r^{-3/2}$, respectively. Substituting these factors and rearranging gives both estimates on $B$.
\end{proof}

The following lemma estimates $\mathcal C$, $\calT$, and $\mathcal D$ on smaller cylinders.

\begin{lemma}[Scale estimates for $\mathcal{C},\calT,\mathcal{D}$]\label{lem:velocity-pressure}
Suppose that $Q_R(\bz)\Subset\R^3\times(0,T)$ and $0<s\le1$. Then the quantities in~\eqref{eq:quantities} satisfy
\begin{equation}\label{eq:C-estimate}
\mathcal{C}(\bz,sR)\le C_a\bigl[s^{4a-6}\sqrt{\mathcal{A}(\bz,R)}\,e(\bz,R)+s^{4a-3}\mathcal{C}(\bz,R)\bigr],
\end{equation}
and
\begin{equation}\label{eq:T-estimate}
\calT(\bz,sR)\le C_a\bigl[s^{4a-3}\calT(\bz,R)+s^{4a-2}\mathcal{A}(\bz,R)
 +s^{2a-7/2}e(\bz,R)\bigr].
\end{equation}
For $0<s\le1/4$, the pressure oscillation satisfies
\begin{equation}\label{eq:D-estimate}
\mathcal{D}(\bz,sR)\le C_a\bigl[s^{4a-6}\sqrt{\mathcal{A}(\bz,R)}\,e(\bz,R)
 +s^{4a-3}\bigl(\mathcal{C}(\bz,R)+\mathcal{D}(\bz,R)\bigr)\bigr].
\end{equation}
Here $C_a$ depends only on $a$, uniformly in $\bz,R,s$.
\end{lemma}

\begin{proof}
By~\eqref{eq:dissipative-rescaling}, take center $(0,0)$ and radius $R=1$. Suppress the center in the scale quantities and write $\Pi=\Pi_{B_1}$.
By~\eqref{eq:time-slices}, $\bu(\cdot,t)\in H^a(\R^3)$ for almost every $t$. Apply~\eqref{eq:affine-L4} of Lemma~\ref{lem:affine-trace} separately at such times with $B=B_1$ and $r=1$, so the coefficients of $\Pi \bu$ may depend on $t$. Integrating over $(-1,0)$ and using the definition of $e(1)$ in~\eqref{eq:quantities}, we obtain
\begin{equation}\label{eq:affine-time-integrals}
\int_{-1}^{0}\|\bu-\Pi \bu\|_{L^4(B_1)}^2\dd t\le C_a e(1).
\end{equation}
By~\eqref{eq:projection-L2}, \eqref{eq:projection-Linfty} with $q=2$, and the definition of $\mathcal A$ in~\eqref{eq:quantities}, we have, for almost every $t\in(-1,0)$,
\[
\|\bu-\Pi\bu\|_{L^2(B_1)}+\|\Pi\bu\|_{L^\infty(B_1)}
\le C\|\bu\|_{L^2(B_1)}
\le C\sqrt{\mathcal A(1)}.
\]
Combining this bound with~\eqref{eq:affine-time-integrals} and the interpolation inequality
\[
\|\bu-\Pi\bu\|_{L^3(B_1)}^3
\le\|\bu-\Pi\bu\|_{L^2(B_1)}\|\bu-\Pi\bu\|_{L^4(B_1)}^2
\]
yields
\begin{equation}\label{eq:velocity-oscillation}
\int_{-1}^{0}\left[\|\bu-\Pi \bu\|_{L^3(B_1)}^3
 +\|\Pi \bu\|_{L^\infty(B_1)}\|\bu-\Pi \bu\|_{L^4(B_1)}^2\right]\dd t
 \le C_a\sqrt{\mathcal{A}(1)}\,e(1)\,.
\end{equation}
With  $q=3$ and $B=B_1$, \eqref{eq:projection-Linfty} gives $\|\Pi \bu\|_{L^\infty(B_1)}\le C\|\bu\|_{L^3(B_1)}$. Hence 
\begin{equation}\label{eq:affine-part-time-integral}
\int_{-1}^{0}\|\Pi \bu\|_{L^\infty(B_1)}^3\dd t\le C \mathcal{C}(1)\,.
\end{equation}
\smallbreak

\textbf{Step 1. The estimate for $\mathcal{C}(s)$.}
For the affine part, \eqref{eq:projection-Linfty} gives $\int_{B_s}|\Pi \bu|^3\dd \bx\le Cs^3\|\bu\|_{L^3(B_1)}^3$. Using $|\bu|^3\le4|\Pi\bu|^3+4|\bu-\Pi\bu|^3$ on $Q_s$, extend the time
integral to $(-1,0)$, and apply~\eqref{eq:velocity-oscillation} to obtain
\begin{equation*}
\begin{aligned}
\mathcal{C}(s)\le& Cs^{4a-6}\int_{-1}^0\|\bu-\Pi \bu\|_{L^3(B_1)}^3\dd t +Cs^{4a-3}\mathcal{C}(1) \\
\le& C_a\bigl[s^{4a-6}\sqrt{\mathcal{A}(1)}\,e(1)+s^{4a-3}\mathcal{C}(1)\bigr].
\end{aligned}
\end{equation*}

\textbf{Step 2. The estimate for $\calT(s)$.}
The supremum in $\calT(s)$ is over $\rho\ge s/4$. For $s/4\le \rho<1/4$, use $|\bu|^2\le2|\Pi \bu|^2+2|\bu-\Pi \bu|^2$, H\"older's inequality, and~\eqref{eq:projection-Linfty} with $q=2$ to get
\begin{equation}\label{eq:tail-near-affine-bound}
\begin{aligned}
\rho^{1-2a}\fint_{B_\rho}|\bu|^2\dd \bx&\le 2\rho^{1-2a}\|\Pi \bu\|_{L^\infty(B_1)}^2
 +2\rho^{1-2a}|B_\rho|^{-1/2}\|\bu-\Pi \bu\|_{L^4(B_\rho)}^2\\
&\le C_a s^{1-2a}\|\bu\|_{L^2(B_1)}^2
 +C_a s^{-2a-1/2}\|\bu-\Pi \bu\|_{L^4(B_1)}^2.
\end{aligned}
\end{equation}
For $\rho\ge1/4$, the supremum is controlled by the one in $\calT(1)$. Use~\eqref{eq:tail-near-affine-bound} for the smaller radii and integrate in time as in the definition of $\calT(s)$. This gives
\[
\begin{aligned}
\calT(s)&\le s^{4a-3}\calT(1)
 +C_as^{2a-2}\int_{-s^{2a}}^0\|\bu\|_{L^2(B_1)}^2\dd t
 +C_as^{2a-7/2}\int_{-s^{2a}}^0\|\bu-\Pi \bu\|_{L^4(B_1)}^2\dd t\\
&\le C_a\bigl[s^{4a-3}\calT(1)+s^{4a-2}\mathcal{A}(1)+s^{2a-7/2}e(1)\bigr].
\end{aligned}
\]
The last line uses $\int_{-s^{2a}}^0\|\bu\|_{L^2(B_1)}^2\dd t\le s^{2a}\mathcal A(1)$ and~\eqref{eq:affine-time-integrals}. This proves~\eqref{eq:T-estimate}.

\smallbreak
\textbf{Step 3. The estimate for $\mathcal{D}(s)$.}
Fix $-1<t<0$ for which~\eqref{eq:time-slices} and the pressure formula~\eqref{eq:pressure-representative} hold, and suppress the time variable.
Choose $\chi\in C_c^\infty(B_1)$ with $0\le\chi\le1$ and $\chi=1$ on $B_{1/2}$. Define the localized pressure by
\begin{equation}\label{eq:pressure-local-components}
\pi_0=\sum_{i,j=1}^3R_iR_j\!\left[
\chi\bigl(u_i u_j-(\Pi \bu)_i(\Pi \bu)_j\bigr)\right].
\end{equation}
The pressure formula~\eqref{eq:pressure-representative} gives, in $B_{1/2}$,
\begin{equation}\label{eq:pressure-affine-laplacian}
-\Delta(\pi-\pi_0)
=\sum_{i,j=1}^3\partial_{x_i}\partial_{x_j}\bigl((\Pi \bu)_i(\Pi \bu)_j\bigr).
\end{equation}
To estimate $\pi_0$, apply the $L^{3/2}(\R^3)$ boundedness of the double Riesz transforms. To estimate the right-hand side of~\eqref{eq:pressure-affine-laplacian}, write $\Pi\bu=\bm c+A\bx$. The double divergence on the right is the constant $(\operatorname{tr}A)^2+\operatorname{tr}(A^2)$. 
By~\eqref{eq:projection-Linfty} with $q=3$, we have
\begin{equation}\label{eq:pressure-global-norms}
\begin{aligned}
&\|\pi_0\|_{L^{3/2}(\R^3)}
 \le C\bigl(\|\bu\|_{L^3(B_1)}^2+\|\Pi \bu\|_{L^3(B_1)}^2\bigr)
 \le C\|\bu\|_{L^3(B_1)}^2,\\
&\|\Delta(\pi-\pi_0)\|_{L^\infty(B_{1/2})}
 \le C\|\nabla\Pi \bu\|_{L^\infty(B_1)}^2
 \le C\|\bu\|_{L^3(B_1)}^2\,.
\end{aligned}
\end{equation}
Set $\beta=\Delta(\pi-\pi_0)$ on $B_{1/2}$. Since $\Delta|\bx|^2=6$, the function $H=\pi-[\pi]_{B_1}-\pi_0-\beta|\bx|^2/6$ is harmonic there. For $0<s\le1/4$, the mean value theorem bounds the deviation of $\pi-\pi_0$ from its average on $B_s$ by $2s\|\nabla(\pi-\pi_0)\|_{L^\infty(B_{1/4})}$. Using $|B_s|=|B_1|s^3$, the triangle inequality, the interior gradient estimate for $H$~\cite[Corollary~8.2, p.~172]{ABR}, and~\eqref{eq:pressure-global-norms}, we obtain
\begin{equation}\label{eq:pressure-remainder-oscillation}
\begin{aligned}
\int_{B_s}\bigl|(\pi-\pi_0)-[\pi-\pi_0]_{B_s}\bigr|^{3/2}\dd \bx
 &\le Cs^{9/2}\|\nabla(\pi-\pi_0)\|_{L^\infty(B_{1/4})}^{3/2}\\
&\le Cs^{9/2}\Bigl(\|\nabla H\|_{L^\infty(B_{1/4})}^{3/2}+|\beta|^{3/2}\Bigr)\\
&\le Cs^{9/2}\Bigl(\|H\|_{L^{3/2}(B_{1/2})}^{3/2}+|\beta|^{3/2}\Bigr)\\
&\le Cs^{9/2}\Bigl(
 \|\pi-[\pi]_{B_1}\|_{L^{3/2}(B_1)}^{3/2}
 +\|\pi_0\|_{L^{3/2}(\R^3)}^{3/2}
 +|\beta|^{3/2}\Bigr)\\
&\le Cs^{9/2}\left(
 \int_{B_1}|\pi-[\pi]_{B_1}|^{3/2}\dd \bx+\|\bu\|_{L^3(B_1)}^3\right).
\end{aligned}
\end{equation}
For the local pressure, we separate the quadratic remainder from the mixed terms in \eqref{eq:pressure-local-components}
by writing   
\begin{equation}\label{eq:pressure-product-decomposition}
u_i u_j-(\Pi \bu)_i(\Pi \bu)_j =(\bu-\Pi \bu)_i(\bu-\Pi \bu)_j +(\bu-\Pi \bu)_i(\Pi \bu)_j+(\Pi \bu)_i(\bu-\Pi \bu)_j.
\end{equation}
First use the triangle inequality and Jensen's inequality to bound the oscillation of $\pi_0$ by its $L^{3/2}(B_s)$ norm. For the quadratic remainder in~\eqref{eq:pressure-product-decomposition}, use the boundedness of $R_iR_j$ on $L^{3/2}(\R^3)$. For the mixed products, using its $L^2(\R^3)$ bound followed by H\"older's inequality on $B_s$, we get
\begin{equation}\label{eq:pressure-local-oscillation}
\begin{aligned}
&\int_{B_s}|\pi_0-[\pi_0]_{B_s}|^{3/2}\dd \bx
 \le 2^{3/2}\int_{B_s}|\pi_0|^{3/2}\dd\bx\\
&\quad\le C\|\bu-\Pi \bu\|_{L^3(B_1)}^3
 +Cs^{3/4}\|\Pi \bu\|_{L^\infty(B_1)}^{3/2}\|\bu-\Pi \bu\|_{L^2(B_1)}^{3/2}\\
&\quad\le C\|\bu-\Pi \bu\|_{L^3(B_1)}^3
 +Cs^{3/4}\|\Pi \bu\|_{L^\infty(B_1)}^{3/2}\|\bu-\Pi \bu\|_{L^4(B_1)}^{3/2}\\
&\quad\le C\Bigl[\|\bu-\Pi \bu\|_{L^3(B_1)}^3
 +\|\Pi \bu\|_{L^\infty(B_1)}\|\bu-\Pi \bu\|_{L^4(B_1)}^2
 +s^3\|\Pi \bu\|_{L^\infty(B_1)}^3\Bigr]\,.
\end{aligned}
\end{equation}
The third inequality in~\eqref{eq:pressure-local-oscillation} follows from H\"older's inequality on $B_1$, and the last from Young's inequality. With $\pi=\pi_0+(\pi-\pi_0)$, combine~\eqref{eq:pressure-remainder-oscillation} and~\eqref{eq:pressure-local-oscillation} to obtain
\begin{equation*}
\begin{aligned}
\int_{B_s}|\pi-[\pi]_{B_s}|^{3/2}\dd \bx \le &C\left( \|\bu-\Pi \bu\|_{L^3(B_1)}^3+\|\Pi \bu\|_{L^\infty(B_1)}\|\bu-\Pi \bu\|_{L^4(B_1)}^2 +s^3\|\Pi \bu\|_{L^\infty(B_1)}^3\right)\\
&+Cs^{9/2}\Big( \int_{B_1}|\pi-[\pi]_{B_1}|^{3/2}\dd \bx+\|\bu\|_{L^3(B_1)}^3\Big).
\end{aligned}
\end{equation*}
Integrate the inequality above in time over $(-s^{2a},0)$ and multiply by the factor $s^{4a-6}$ in $\mathcal{D}(s)$. Equations~\eqref{eq:velocity-oscillation} and~\eqref{eq:affine-part-time-integral} then give
\[
\begin{aligned}
\mathcal{D}(s)&\le C_a\bigl(s^{4a-6}\sqrt{\mathcal{A}(1)}\,e(1)+s^{4a-3}\mathcal{C}(1)
 +s^{4a-3/2}\bigl(\mathcal{C}(1)+\mathcal{D}(1)\bigr)\bigr)\\
&\le C_a\bigl(s^{4a-6}\sqrt{\mathcal{A}(1)}\,e(1)+s^{4a-3}\bigl(\mathcal{C}(1)+\mathcal{D}(1)\bigr)\bigr).
\end{aligned}
\]
The last inequality uses $s^{4a-3/2}\le s^{4a-3}$. This proves \eqref{eq:D-estimate} at unit scale and completes
the proof by rescaling. 
\end{proof}

\subsection{\texorpdfstring{$\varepsilon$}{epsilon}-regularity and scale recurrence}\label{subsec:recurrence}

We now derive a positive lower bound for $\mathcal Y$  at every singular point by using the excess decay
estimate of Colombo, De Lellis, and Massaccesi \cite{CDLM}.
\smallbreak

\begin{lemma}[$\varepsilon$-regularity]\label{lem:sym-regularity}
Let $(\bu,\pi)$ be a finite-energy suitable weak solution in the sense of Definition~\ref{def:suitable}. There exists $\sigma_a>0$, depending only on $a$, such that if $Q_r(\bz)\Subset\R^3\times(0,T)$ and
\begin{equation}\label{eq:backward-regularity}
\mathcal C(\bz,r)+\mathcal D(\bz,r)+\calT(\bz,r)<\sigma_a,
\end{equation}
then $\bu\in L^\infty(Q_{r/2}(\bz))$ and $\bz$ is regular. In particular, at each singular point $\bz\in\mathcal S$ and every $r$ with $Q_r(\bz)\Subset\R^3\times(0,T)$,
\begin{equation}\label{eq:sym-epsilon}
\sigma_a\le\mathcal C(\bz,r)+\mathcal D(\bz,r)+\calT(\bz,r)\le\mathcal Y(\bz,r).
\end{equation}
\end{lemma}

\begin{proof}
We follow the proof of~\cite[Theorem 2.9]{CDLM}. Its smallness condition is formulated with $|\pi|^{3/2}$, whereas the present criterion uses pressure oscillation. We therefore use the excess from~\cite[Definition 4.1]{CDLM} and the corresponding decay estimate~\cite[Proposition 6.1]{CDLM}; the comparison below shows that these quantities are controlled by \eqref{eq:backward-regularity}.
\smallbreak

First compare the tail in~\cite[equation (2.17)]{CDLM} with $\calT$. Since $(s/\rho)^{a+1}\le4^{a+1}$ for $\rho\ge s/4$, we have
\begin{equation}\label{eq:cdlm-tail-comparison}
s^{5a-2}\int_{t_{\bz}-s^{2a}}^{t_{\bz}}
\sup_{\rho\ge s/4}\rho^{-3a}\fint_{B_\rho(\bx_{\bz})}|\bu|^2\dd\bx\dd t
\le4^{a+1}\calT(\bz,s).
\end{equation}
Fix a finite $S\in(t_{\bz},T)$ and rescale the solution on $\R^3\times(0,S)$ by~\eqref{eq:dissipative-rescaling} with $\ell=r/2$. The rescaled pair, still denoted by $(\bu,\pi)$, is defined on $\R^3\times I$, where
\[
I=\left(-\frac{t_{\bz}}{\ell^{2a}},\frac{S-t_{\bz}}{\ell^{2a}}\right),
\qquad Q_2\Subset\R^3\times I.
\]
Rescaling preserves the whole-space pressure formula~\eqref{eq:pressure-representative} and the energy inequalities, with the initial trace at the left endpoint of $I$. Since $I$ is bounded, \eqref{eq:solution-energy-class} also gives $\bu\in L^2(I;H^a(\R^3))$. Thus the rescaled solution is suitable in the sense of~\cite[Definitions 2.1 and 2.7]{CDLM}.
\smallbreak

For $\bw=(\bx_{\bw},t_{\bw})\in Q_1$, let $\bm m_0=\bm m_0(\bw)=\fint_{Q_1(\bw)}\bu\dd\bx\dd t$ and denote by $E(\bw,s)$ the excess of~\cite[Definition 4.1]{CDLM} centered at $\bw$. At unit scale,
\begin{equation}\label{eq:cdlm-excess}
\begin{aligned}
E(\bw,1)
&=\left(\fint_{Q_1(\bw)}|\bu-\bm m_0|^3\dd\bx\dd t\right)^{1/3}
+
\left(\fint_{Q_1(\bw)}|\pi-[\pi]_{B_1(\bx_{\bw})}(t)|^{3/2}\dd\bx\dd t\right)^{2/3}\\
&\quad+\left(\int_{t_{\bw}-1}^{t_{\bw}}\sup_{\rho\ge1/4}\rho^{-3a}
\fint_{B_\rho(\bx_{\bw})}|\bu-\bm m_0|^2\dd\bx\dd t\right)^{1/2}.
\end{aligned}
\end{equation}
Since $Q_1(\bw)\Subset Q_2$, H\"older's inequality bounds both the first term and $|\bm m_0|$ by $C_a\mathcal C(2)^{1/3}$. Applying Jensen's inequality on $B_1(\bx_{\bw})$ to $\pi-[\pi]_{B_2}(t)$ and using the triangle inequality, we obtain
\[
\|\pi-[\pi]_{B_1(\bx_{\bw})}(t)\|_{L^{3/2}(Q_1(\bw))}
\le2\|\pi-[\pi]_{B_2}(t)\|_{L^{3/2}(Q_2)}
\le C_a\mathcal D(2)^{2/3}.
\]
For $\rho\ge1/4$, we have $B_\rho(\bx_{\bw})\subset B_{\rho+1}$ and $\rho+1\le5\rho$. Thus
\[
\rho^{-3a}\fint_{B_\rho(\bx_{\bw})}|\bu|^2\dd\bx
\le5^{3+3a}(\rho+1)^{-3a}\fint_{B_{\rho+1}}|\bu|^2\dd\bx.
\]
Using $|\bu-\bm m_0|^2\le2|\bu|^2+2|\bm m_0|^2$ and applying~\eqref{eq:cdlm-tail-comparison} with $s=2$ at the origin, we get
\[
\int_{t_{\bw}-1}^{t_{\bw}}\sup_{\rho\ge1/4}\rho^{-3a}
\fint_{B_\rho(\bx_{\bw})}|\bu-\bm m_0|^2\dd\bx\dd t
\le C_a\bigl(\calT(2)+|\bm m_0|^2\bigr).
\]
Combining these bounds in~\eqref{eq:cdlm-excess} gives
\begin{equation}\label{eq:cdlm-unit-smallness}
\sup_{\bw\in Q_1}\bigl(E(\bw,1)+|\bm m_0(\bw)|\bigr)
\le C_a\bigl(\mathcal C(2)^{1/3}+\mathcal D(2)^{2/3}+\calT(2)^{1/2}\bigr).
\end{equation}

Let $\vartheta\in(0,1/2)$ and $\eta_a>0$ be the scale ratio and excess threshold in~\cite[Proposition 6.1]{CDLM} for $M=1$. Fix $\bw\in Q_1$ and, for $k\ge0$, set
\[
E_k=E(\bw,\vartheta^k),\qquad
\bm m_k=\fint_{Q_{\vartheta^k}(\bw)}\bu\dd\bx\dd t,\qquad
c_\vartheta=\vartheta^{-(3+2a)/3}.
\]
If $E_k\le\eta_a$ and $|\bm m_k|\le1$, the proposition and H\"older's inequality give
\[
E_{k+1}\le\tfrac12 E_k,\qquad
|\bm m_{k+1}-\bm m_k|\le c_\vartheta E_k.
\]
Here $c_\vartheta$ is the cube root of the ratio of the two cylinder volumes. After rescaling, \eqref{eq:backward-regularity} reads $\mathcal C(2)+\mathcal D(2)+\calT(2)<\sigma_a$. For $\sigma_a$ sufficiently small, \eqref{eq:cdlm-unit-smallness} therefore gives
\[
E_0\le\eta_a,\qquad |\bm m_0|+2c_\vartheta E_0\le1
\quad\text{for all }\bw\in Q_1.
\]
The two estimates at step $k$ give
\[
|\bm m_{k+1}|+2c_\vartheta E_{k+1}
\le|\bm m_k|+c_\vartheta E_k+2c_\vartheta E_{k+1}
\le|\bm m_k|+2c_\vartheta E_k.
\]
Induction now yields $E_k\le2^{-k}E_0$ and $|\bm m_k|\le1$ for all $k\ge0$. The backward cylinders form a differentiation basis in the doubling metric space associated with $d_a$. Hence the Lebesgue differentiation theorem gives
\[
|\bu(\bw)|=\lim_{k\to\infty}|\bm m_k|\le1
\quad\text{for almost every }\bw\in Q_1.
\]
Rescaling back, we obtain $\bu\in L^\infty(Q_{r/2}(\bz))$.
\smallbreak

It remains to place the terminal point $\bz$ in an open set of boundedness.
For fixed $\bx_{\bz}$ and $r$, the time integrands in $\mathcal C$, $\mathcal D$,
and $\calT$ are locally integrable by~\eqref{eq:spacetime-integrability},
Jensen's inequality, and~\eqref{eq:tail-integrand-bound}.
Their integrals over a moving time interval are continuous in its right endpoint.
Thus the strict inequality~\eqref{eq:backward-regularity} persists at
$\bz_\delta=(\bx_{\bz},t_{\bz}+\delta)$ for some
$0<\delta<\min\{(r/2)^{2a},T-t_{\bz}\}$. The preceding argument gives $\bu\in L^\infty(Q_{r/2}(\bz_\delta))$. Since $\bz$ lies inside this open cylinder, it is regular. Taking the contrapositive gives~\eqref{eq:sym-epsilon}.
\end{proof}

Lemmas~\ref{lem:sym-energy-W} and~\ref{lem:velocity-pressure} give a recurrence for $\mathcal Y$. The lower bound~\eqref{eq:sym-epsilon} controls the coefficient of the mixed dissipation term.

\begin{lemma}[Scale inequality]\label{lem:recurrence}
Fix $K_0=512$. There exists an integer $M=M(a)$ such that $\theta=2^{-M}<1/(8K_0)$ and, for every $\bz\in\mathcal S$ and $r>0$ with $Q_r(\bz)\Subset\R^3\times(0,T)$,
\begin{equation}\label{eq:mixed-recurrence}
\mathcal{Y}(\bz,\theta r)\le\frac14\mathcal{Y}(\bz,r)
+C_a\bigl(1+\sigma_a^{-1/2}\bigr)\sqrt{\mathcal{Y}(\bz,r)}\,e(\bz,r/K_0).
\end{equation}
Here, $C_a$ and $\theta$ are independent of the choice of a valid threshold $\sigma_a$ in Lemma~\ref{lem:sym-regularity}.
\end{lemma}

\begin{proof}
Let $Q_R(\bz)\Subset\R^3\times(0,T)$ and $0<s<1/8$.
Use the local energy estimate~\eqref{eq:sym-local-energy} of Lemma~\ref{lem:sym-energy-W} at radius $2sR$ to obtain
\begin{equation}\label{eq:recurrence-local-energy-control}
\mathcal{A}(\bz,sR)\le C_a\bigl(\mathcal{C}(\bz,2sR)+\mathcal{D}(\bz,2sR)+\calT(\bz,2sR)\bigr).
\end{equation}
Since $2s<1/4$, the bounds~\eqref{eq:C-estimate}--\eqref{eq:D-estimate} of Lemma~\ref{lem:velocity-pressure} apply at radius $R$ with ratios $s$ and $2s$. Together with~\eqref{eq:recurrence-local-energy-control}, they bound the sum $\mathcal{Y}$ in~\eqref{eq:quantities} by
\begin{equation}\label{eq:sym-combined}
\begin{aligned}
\mathcal{Y}(\bz,sR)
&\le C_a\Bigl(
 s^{4a-3}\bigl(\mathcal{C}(\bz,R)+\mathcal{D}(\bz,R)+\calT(\bz,R)\bigr)+s^{4a-2}\mathcal{A}(\bz,R)\\
&\phantom{\le C_a\Bigl[}{}+\bigl(s^{4a-6}\sqrt{\mathcal{A}(\bz,R)}+s^{2a-7/2}\bigr)e(\bz,R)\Bigr)\\
&\le C_as^{4a-3}\mathcal{Y}(\bz,R)
 +C_as^{4a-6}\bigl(1+\sqrt{\mathcal{Y}(\bz,R)}\bigr)e(\bz,R).
\end{aligned}
\end{equation}
The last bound uses $\mathcal{A},\mathcal{C},\mathcal{D},\calT\le \mathcal{Y}$ from~\eqref{eq:quantities}, as well as $s^{4a-2}\le s^{4a-3}$ and $s^{2a-7/2}\le s^{4a-6}$, since $0<s<1$ and $a<5/4$.
\smallbreak

Since $K_0$ is fixed, \eqref{eq:sym-scale-comparison} in Lemma~\ref{lem:parameter-properties} with $\lambda=1/K_0$ gives $\mathcal{Y}(\bz,r/K_0)\le C_a\mathcal{Y}(\bz,r)$.
For $0<\theta<1/(8K_0)$, substitute $R=r/K_0$ and $s=K_0\theta$ into~\eqref{eq:sym-combined} and use this comparison. Then
\begin{equation}\label{eq:recurrence-prechoice-bound}
\mathcal{Y}(\bz,\theta r)
\le L_a(K_0\theta)^{4a-3}\mathcal{Y}(\bz,r)
+C_a(K_0\theta)^{4a-6}
 \bigl(1+\sqrt{\mathcal{Y}(\bz,r)}\bigr)e(\bz,r/K_0).
\end{equation}
The constant $L_a>0$ depends only on $a$. Since $4a-3>0$, we can choose an integer $M$ large enough that
\begin{equation}\label{eq:recurrence-scale-choice}
\theta=2^{-M}<\frac1{8K_0},\qquad
L_a(K_0\theta)^{4a-3}\le\frac14.
\end{equation}
We absorb the fixed factor $(K_0\theta)^{4a-6}$ into $C_a$. If $\bz\in\mathcal S$, the lower bound~\eqref{eq:sym-epsilon} gives $\mathcal{Y}(\bz,r)\ge\sigma_a$, hence
\[
1+\sqrt{\mathcal{Y}(\bz,r)}\le\bigl(1+\sigma_a^{-1/2}\bigr)\sqrt{\mathcal{Y}(\bz,r)}.
\]
Substituting this bound and~\eqref{eq:recurrence-scale-choice} into~\eqref{eq:recurrence-prechoice-bound} gives~\eqref{eq:mixed-recurrence}.
\end{proof}

\section{Summing the scale recurrence}\label{sec:weighted}

We take logarithms in~\eqref{eq:mixed-recurrence}, sum over scales, and integrate against a measure on the singular set. We control overlap between nested cylinders by weighting the mixed dissipation in the extension height, adapting the spacetime estimate of Lin~\cite[Lemma 4]{Lin2026Gauge}.
\subsection{Weighted summation on time-truncated dyadic boxes}\label{subsec:dyadic-boxes}

We truncate each time interval so that the corresponding box fits inside a backward cylinder
ending at a singular point. Fix $\ell_0>0$ and take standard nested dyadic grids with base lengths $\ell_0$ in space and $\ell_0^{2a}$ in time (see Grafakos~\cite[Section~6.4]{Grafakos}). For each $n\in\mathbb Z$, form the generation-$n$ base boxes $Q=X\times I$ by pairing the spatial cubes $X$ of generation $n$ with the time intervals $I$ of generation $\lfloor2an\rfloor$. The spatial side length $\ell_n=\ell_0 2^{-n}$ will also serve as the extension height. The time interval has length $|I|=\ell_0^{2a}2^{-\lfloor2an\rfloor}$, so
\begin{equation}\label{eq:dyadic-time-lengths}
\ell_n^{2a}\le\ell_0^{2a}2^{-\lfloor2an\rfloor}<2\ell_n^{2a}.
\end{equation}
Grid cells are half-open, with the left endpoint included in each coordinate. Boxes at a given generation are disjoint, and boxes at different generations are nested or disjoint. The generation-$(n+1)$ boxes contained in a generation-$n$ box $Q$ are its children. They partition $Q$ and each has a unique parent.
By this partition, every nonnegative Borel measure $\mu$ satisfies the following identity even if it charges grid boundaries,
\begin{equation}\label{eq:base-child-mass-additivity}
\mu(Q)=\sum_{P\text{ child of }Q}\mu(P).
\end{equation}

To preserve nesting, assign each base box $Q$ a cutoff time $\tau_Q\in[-\infty,\infty]$ with $\tau_P\le\tau_Q$ for each child $P$. For $Q=X\times I$, set
\begin{equation}\label{eq:truncated-boxes}
J_Q=I\cap(-\infty,\tau_Q),\qquad
Q^\dagger=X\times(0,\ell_n)\times J_Q.
\end{equation}
We call $Q^\dagger$ the truncated box associated with $Q$. When $\tau_Q=-\infty$, both $J_Q$ and $Q^\dagger$ are empty.
The truncated boxes are still nested or disjoint. For every child $P$ of a generation-$n$ box $Q=X\times I$, we have
\begin{equation}\label{eq:truncated-child-inclusion}
P^\dagger\subset X\times(0,\ell_n/2)\times J_Q\subset Q^\dagger.
\end{equation}

\begin{lemma}[Height-weighted mass estimate]\label{lem:height-mass-trace}
Let $\mu$ and $\nu$ be finite nonnegative Borel measures on $\R^3\times\R$ and $\R^4_+\times\R$, respectively. Use the grids and cutoff times above, with $Q^\dagger$ defined by~\eqref{eq:truncated-boxes}. In particular, $\mu(Q)$ refers to the full base box, whereas $\nu(Q^\dagger)$ refers to the truncated box. For every $n_0\in\mathbb Z$ and $\eta>0$, we have 
\begin{equation}\label{eq:height-mass-trace}
\sum_{n\ge n_0}\ \sum_{\substack{Q\text{ at generation }n\\\nu(Q^\dagger)>0}}
\sqrt{\frac{\mu(Q)}{\nu(Q^\dagger)}}
\int_{Q^\dagger}\left(\frac y{\ell_n}\right)^\eta\dd\nu
\le\frac{2}{1-2^{-\eta}}
\sqrt{\mu(\R^3\times\R)\nu(\R^4_+\times\R)}.
\end{equation}
\end{lemma}

\begin{proof}

\textbf{Step 1. Decomposition by relative height.}
Fix a generation-$n$ box $Q$. For each integer $k\ge0$, let $\nu_k(Q)$ be the mass below height $2^{-k}\ell_n$ in $Q^\dagger$,
\begin{equation}\label{eq:height-cumulative-mass}
\nu_k(Q)=\nu\bigl(X\times(0,2^{-k}\ell_n)\times J_Q\bigr),
\qquad Q=X\times I.
\end{equation}
Each child $P$ of $Q$ has spatial side length $\ell_{n+1}=\ell_n/2$ and satisfies $J_P\subset J_Q$ by~\eqref{eq:truncated-child-inclusion}. At fixed $k$, the disjoint regions defining $\nu_k(P)$ therefore lie strictly below height $2^{-k}\ell_{n+1}=2^{-k-1}\ell_n$. Subtracting their masses from the parent mass bounds the mass of the strip above them,
\begin{equation}\label{eq:height-mass-defect}
\delta_k(Q):=\nu_k(Q)-\sum_{P\text{ child of }Q}\nu_k(P)
\ge\nu\bigl(X\times[2^{-k-1}\ell_n,2^{-k}\ell_n)\times J_Q\bigr)\ge0.
\end{equation}

The strips $X\times[2^{-k-1}\ell_n,2^{-k}\ell_n)\times J_Q$, $k=0,1,2,\ldots$, partition $Q^\dagger$. On the $k$th strip the weight $(\frac{y}{\ell_n})^\eta$ is at most $2^{-k\eta}$.
Using~\eqref{eq:height-mass-defect}, we obtain
\begin{equation}\label{eq:height-strip-bound}
\int_{Q^\dagger}\left(\frac y{\ell_n}\right)^\eta\dd\nu
=\sum_{k\ge0}\int_{X\times[2^{-k-1}\ell_n,2^{-k}\ell_n)\times J_Q}
\left(\frac y{\ell_n}\right)^\eta\dd\nu
\le\sum_{k\ge0}2^{-k\eta}\delta_k(Q).
\end{equation}
Fix a base box $Q$ with $\nu(Q^\dagger)>0$. By~\eqref{eq:height-cumulative-mass}, $\nu_k(Q)\le\nu_0(Q)=\nu(Q^\dagger)$. If $\nu_k(Q)=0$, then $\delta_k(Q)=0$ by~\eqref{eq:height-mass-defect}. Thus~\eqref{eq:height-strip-bound} gives
\begin{equation}\label{eq:height-box-cost}
\sqrt{\frac{\mu(Q)}{\nu(Q^\dagger)}}
\int_{Q^\dagger}\left(\frac y{\ell_n}\right)^\eta\dd\nu
\le\sum_{\substack{k\ge0\\\nu_k(Q)>0}}2^{-k\eta}
\frac{\sqrt{\mu(Q)}\,\delta_k(Q)}{\sqrt{\nu(Q^\dagger)}}
\le\sum_{\substack{k\ge0\\\nu_k(Q)>0}}2^{-k\eta}
\frac{\sqrt{\mu(Q)}\,\delta_k(Q)}{\sqrt{\nu_k(Q)}}.
\end{equation}

\textbf{Step 2. Summation over generations at fixed relative height.}
Fix $k\ge0$. By Cauchy--Schwarz and the mass identities~\eqref{eq:base-child-mass-additivity} and~\eqref{eq:height-mass-defect}, we have
\begin{equation}\label{eq:child-mass-sum}
\begin{aligned}
\sum_{P\text{ child of }Q}\sqrt{\mu(P)\nu_k(P)}
&\le\left(\sum_{P\text{ child of }Q}\mu(P)\right)^{1/2}
   \left(\sum_{P\text{ child of }Q}\nu_k(P)\right)^{1/2}\\
&=\sqrt{\mu(Q)\bigl(\nu_k(Q)-\delta_k(Q)\bigr)}.
\end{aligned}
\end{equation}
For $\nu_k(Q)>0$, use $0\le\delta_k(Q)\le\nu_k(Q)$ and~\eqref{eq:child-mass-sum} to obtain
\begin{equation}\label{eq:parent-child-mass}
\begin{aligned}
\frac{\sqrt{\mu(Q)}\,\delta_k(Q)}{\sqrt{\nu_k(Q)}}
&\le\frac{2\sqrt{\mu(Q)}\,\delta_k(Q)}
{\sqrt{\nu_k(Q)}+\sqrt{\nu_k(Q)-\delta_k(Q)}}\\
&=2\sqrt{\mu(Q)}\left[\sqrt{\nu_k(Q)}-
\sqrt{\nu_k(Q)-\delta_k(Q)}\right]\\
&\le2\left[\sqrt{\mu(Q)\nu_k(Q)}
-\sum_{P\text{ child of }Q}\sqrt{\mu(P)\nu_k(P)}\right].
\end{aligned}
\end{equation}
If $\nu_k(Q)=0$, then $\delta_k(Q)=0$ and all the child masses $\nu_k(P)$ vanish. We interpret the left-hand side of \eqref{eq:parent-child-mass} as zero in this case.
\smallbreak

Since boxes in each generation are disjoint, Cauchy--Schwarz gives
\begin{equation}\label{eq:generation-mass-bound}
\sum_{Q\text{ at generation }n}\sqrt{\mu(Q)\nu_k(Q)}
\le\sqrt{\mu(\R^3\times\R)\nu(\R^4_+\times\R)}<\infty.
\end{equation}
Because each child has a unique parent and the generation sums are finite by~\eqref{eq:generation-mass-bound}, summing~\eqref{eq:parent-child-mass} from $n_0$ to $N$ cancels the intermediate terms and gives
\begin{equation}\label{eq:finite-generation-telescoping}
\begin{aligned}
&\sum_{n=n_0}^{N}\ \sum_{\substack{Q\text{ at generation }n\\\nu_k(Q)>0}}
\frac{\sqrt{\mu(Q)}\,\delta_k(Q)}{\sqrt{\nu_k(Q)}}\\
&\le2\sum_{Q\text{ at generation }n_0}\sqrt{\mu(Q)\nu_k(Q)}
-2\sum_{Q\text{ at generation }N+1}\sqrt{\mu(Q)\nu_k(Q)}.
\end{aligned}
\end{equation}
Drop the nonpositive terminal term in~\eqref{eq:finite-generation-telescoping} and apply~\eqref{eq:generation-mass-bound} at $n=n_0$. For fixed $k$, the remaining nonnegative partial sums increase to the full sum as $N\to\infty$, giving
\begin{equation}\label{eq:parent-child-cumulative}
\sum_{n\ge n_0}\ \sum_{\substack{Q\text{ at generation }n\\\nu_k(Q)>0}}
\frac{\sqrt{\mu(Q)}\,\delta_k(Q)}{\sqrt{\nu_k(Q)}}
\le2\sqrt{\mu(\R^3\times\R)\nu(\R^4_+\times\R)}.
\end{equation}
Sum~\eqref{eq:height-box-cost} over $n,Q$ and use Tonelli's theorem and the uniform bound~\eqref{eq:parent-child-cumulative} in $k$ to obtain
\begin{align*}
&\sum_{n\ge n_0}\ \sum_{\substack{Q\text{ at generation }n\\\nu(Q^\dagger)>0}}
\sqrt{\frac{\mu(Q)}{\nu(Q^\dagger)}}
\int_{Q^\dagger}\left(\frac y{\ell_n}\right)^\eta\dd\nu\\
&\le2\sum_{k\ge0}2^{-k\eta}
\sqrt{\mu(\R^3\times\R)\nu(\R^4_+\times\R)}
=\frac{2}{1-2^{-\eta}}\sqrt{\mu(\R^3\times\R)\nu(\R^4_+\times\R)}.
\qedhere
\end{align*}
\end{proof}

As before, let $p=(5-a)/2$ and $b=3-2a$. For a nonnegative measurable function $g$ on $\R^4_+\times\R$ and a generation-$n$ base box $Q=X\times I$, define the normalized mixed-norm quantity $e_Q$ using the interval in~\eqref{eq:truncated-boxes} by 
\begin{equation}\label{eq:dyadic-energy-quantities}
e_Q=\ell_n^{2a+2-2(7-2a)/p}\int_{J_Q}
\left(\int_{X\times(0,\ell_n)}g^p y^b\dd \bx\dd y\right)^{2/p}\dd t.
\end{equation}

\begin{proposition}[Measure-weighted dyadic mixed-norm estimate]\label{prop:mixed-dyadic-trace}
Let $g$ be as above and let $\dd\nu=g^2 y^b\dd \bx\dd y\dd t$. Assume that $\nu(\R^4_+\times\R)<\infty$.
Let $m:(0,r_*]\to[1,\infty)$ be the factor in $h(r)=r^{5-4a}m(r)$ satisfying~\eqref{eq:gauge}. Fix a finite nonnegative Borel measure $\mu$ on $\R^3\times\R$ and an integer $n_0\in\mathbb Z$ with $\ell_{n_0}\le r_*$, so that $m(\ell_n)$ is defined for every $n\ge n_0$.
Suppose there is a constant $C_\mu\ge0$ such that every generation-$n$ box $Q$ satisfies
\begin{equation}\label{eq:mixed-dyadic-growth}
\mu(Q)\le C_\mu\ell_n^{5-4a}m(\ell_n),\qquad n\ge n_0.
\end{equation}
Then
\begin{equation}\label{eq:mixed-dyadic-trace}
\sum_{n\ge n_0}\ \sum_{\substack{Q\text{ at generation }n\\\nu(Q^\dagger)>0}}
\frac{\ell_n^{(5-4a)/2}\mu(Q)e_Q}{\sqrt{\nu(Q^\dagger)m(\ell_n)}}
\le C_a\sqrt{C_\mu\mu(\R^3\times\R)\nu(\R^4_+\times\R)}.
\end{equation}
If $\nu(Q^\dagger)=0$, then $e_Q=0$.
Here $C_a$ depends only on $a$, independently of the cutoff times $\tau_Q$.
\end{proposition}

\begin{proof}
Applying Lemma~\ref{lem:height-mass-trace} requires a positive power of $\frac{y}{\ell_n}$ in the quadratic integral. Choose its exponent so that the complementary weight in H\"older's inequality is integrable at $y=0$, namely,
\begin{equation}\label{eq:dyadic-height-exponent}
\eta=\frac{(2-a)(2-p)}p=\frac{(2-a)(a-1)}{5-a}>0.
\end{equation}
For almost every time, factor the integrand as $g^p=\bigl[g^2(\frac{y}{\ell_n})^\eta\bigr]^{p/2}(\frac{y}{\ell_n})^{-\eta p/2}$.
Apply H\"older's inequality with respect to $y^b\dd \bx\dd y$ and use $\eta p/(2-p)=2-a$ to get
\begin{align*}
&\Big(\int_{X\times(0,\ell_n)}g^p y^b\dd \bx\dd y\Big)^{2/p}\\*
&\le\Big(\int_{X\times(0,\ell_n)}g^2
\big(\frac y{\ell_n}\big)^\eta y^b\dd \bx\dd y\Big)
 \times\Big(\int_{X\times(0,\ell_n)}
\big(\frac y{\ell_n}\big)^{-(2-a)} y^b\dd \bx\dd y\Big)^{(2-p)/p}\displaybreak[2]\\
&=\Big(\frac{\ell_n^{7-2a}}{2-a}\Big)^{(2-p)/p}
\int_{X\times(0,\ell_n)}g^2\big(\frac y{\ell_n}\big)^\eta y^b\dd \bx\dd y.
\end{align*}
The last equality uses $b-(2-a)=1-a>-1$. The spatial factor combines
with the normalization in~\eqref{eq:dyadic-energy-quantities} according to
\[
 2a+2-\frac{2(7-2a)}p+(7-2a)\frac{2-p}p=4a-5.
\]
Integrating in time over $J_Q$ gives
\begin{equation}\label{eq:height-weighted-mixed}
e_Q\le C_a\ell_n^{4a-5}
\int_{Q^\dagger}\big(\frac y{\ell_n}\big)^\eta\dd\nu\le C_a\ell_n^{4a-5}\nu(Q^\dagger).
\end{equation}
The second inequality follows from $0<\big(\frac{y}{\ell_n}\big)^\eta\le1$.
For $\nu(Q^\dagger)>0$, combine the first inequality in~\eqref{eq:height-weighted-mixed} with the growth bound~\eqref{eq:mixed-dyadic-growth} to obtain
\begin{equation}\label{eq:dyadic-weighted-box-cost}
\frac{\ell_n^{(5-4a)/2}\mu(Q)e_Q}{\sqrt{\nu(Q^\dagger)m(\ell_n)}}
\le C_a\frac{\mu(Q)}{\sqrt{\ell_n^{5-4a}m(\ell_n)}}
\frac{\displaystyle\int_{Q^\dagger}\big(\frac{y}{\ell_n}\big)^\eta\dd\nu}{\sqrt{\nu(Q^\dagger)}}
\le C_a\sqrt{C_\mu}
\sqrt{\frac{\mu(Q)}{\nu(Q^\dagger)}}
\int_{Q^\dagger}\left(\frac y{\ell_n}\right)^\eta\dd\nu.
\end{equation}
Sum~\eqref{eq:dyadic-weighted-box-cost} over the generations and boxes with $\nu(Q^\dagger)>0$ and apply Lemma~\ref{lem:height-mass-trace}. The resulting constant in~\eqref{eq:mixed-dyadic-trace} depends only on $a$, since $\eta$ does.
\end{proof}

\begin{remark}[The endpoint $a=1$]
At the classical Navier--Stokes endpoint $a=1$, the exponents in~\eqref{eq:dyadic-height-exponent} become $p=2$ and $\eta=0$. The geometric series $\sum_{k\ge0}2^{-k\eta}$ in the proof of~\eqref{eq:height-mass-trace} then diverges. For the classical equations, Lin~\cite[Lemma~4]{Lin2026Gauge} estimates $\nabla\bu$ directly in spacetime, using spatial exponent $12/7$.
\end{remark}

\subsection{From spacetime cylinders to dyadic boxes}\label{subsec:cylinders-to-boxes}


Proposition~\ref{prop:mixed-dyadic-trace} applies to nested, time-truncated dyadic boxes. To connect it with the backward parabolic cylinders centered at singular points, we construct a finite family of shifted dyadic grids that uniformly cover all small cylinders around nearby points of a compact subset $\Sigma\subset\mathcal S$.
In what follows, fix a nonempty compact set $\Sigma\subset\mathcal{S}$ and a radius $0<R\le r_*$ such that $Q_R(\bz)\Subset\R^3\times(0,T)$ for every $\bz\in\Sigma$. Define
\begin{equation}\label{eq:singular-cylinder-union}
V_\Sigma(R)=\bigcup_{\bz\in\Sigma}Q_R^*(\bz).
\end{equation}
Use $K_0=512$ and the scale ratio $\theta=2^{-M}<1/(8K_0)$ from Lemma~\ref{lem:recurrence}, and put $r_j=R\theta^j$ for $j\ge0$.

Set $\ell_0=R/32$ and $\ell_n=2^{-n}\ell_0$. For a base box $Q=X\times I$ of generation $n\ge0$, \eqref{eq:metric} and~\eqref{eq:dyadic-time-lengths} give
\begin{equation}\label{eq:base-box-diameter}
\operatorname{diam}_{d_a}(\overline Q)
\le\max\{\sqrt3,2^{1/(2a)}\}\ell_n<2\ell_n .
\end{equation}
Let $\bcQ$ have spatial coordinate at the center of $X$ and time coordinate $\sup I$. Since $I$ excludes its right endpoint,
\begin{equation}\label{eq:base-box-cylinder}
Q\subset Q_{2\ell_n}(\bcQ).
\end{equation}
We have the following lemma.

\begin{lemma}[A common cover for nearby cylinders]\label{lem:common-backward-box}
One can choose a family of at most  $3^4$ nested product grids and cutoff times $\tau_Q$ with $\tau_P\le\tau_Q$ for every child $P$ of $Q$ so that the truncated boxes in~\eqref{eq:truncated-boxes} have the following properties.

\noindent\textup{(i)} For every $\bz\in\Sigma$ and integer $j\ge0$, one can choose a generation-$Mj$ base box $\widehat Q$ containing $\bz$ in one of the grids and a point $\widehat{\bzeta}\in\Sigma$ with $d_a(\bz,\widehat{\bzeta})<r_j/4$ such that
\begin{equation}\label{eq:selected-cylinder-inclusions}
\bigcup_{\substack{\bzeta\in\Sigma\\d_a(\bzeta,\bz)<r_{j+1}/4}}
Q_{r_j/K_0}^*(\bzeta)\subset\widehat Q^\dagger\subset Q_{r_j/4}^*(\widehat{\bzeta}).
\end{equation}
\noindent\textup{(ii)} In every grid, $Q^\dagger\subset V_\Sigma(R)$ for each base box $Q$ of generation $n\ge0$.
\end{lemma}

\begin{proof}
We first construct grids so that every $d_a$-ball of radius $\ell_n/8$ lies in a generation-$n$ base box of one of the grids, for every $n\ge0$. Consider the translates of a one-dimensional dyadic grid of base length $L$ by $0,L/3,2L/3$ (see Hyt\"onen--Kairema~\cite[Section~1 and Theorem~4.1]{HK}). At generation $k\ge0$, the cells have length $s=L2^{-k}$. Since $2^k\equiv\pm1\pmod 3$, the combined boundary points have spacing $s/3$. Any interval shorter than $s/3$ meets the boundary of at most one grid and therefore lies in a cell of another grid.
\smallbreak

Take $L=\ell_0$ in each spatial direction and $L=\ell_0^{2a}$ in time. Independent shifts in the four coordinates give  $3^4$ nested product grids. A $d_a$-ball of radius $\ell_n/8$ projects onto each spatial coordinate in an interval of length $\ell_n/4<\ell_n/3$. By~\eqref{eq:dyadic-time-lengths}, the length of its time projection satisfies
\[
2(\ell_n/8)^{2a}<\ell_n^{2a}/3\le |I|/3,
\]
where $I$ is the time interval of a generation-$n$ box. The one-dimensional covering property in each coordinate gives the desired box.
\smallbreak

For each base box $Q$, set
\begin{equation}\label{eq:singular-box-time-cutoff}
\tau_Q=\max\{t_{\bzeta}:\bzeta\in\Sigma\cap\overline Q\},
\qquad \max\varnothing:=-\infty.
\end{equation}
Every child $P$ of $Q$ satisfies $\tau_P\le\tau_Q$ since $\overline P\subset\overline Q$. Fix $\bz\in\Sigma$ and an integer $j\ge0$. Since $\ell_0=R/32$, $\theta=2^{-M}$, and $K_0=512$, we have
\begin{equation}\label{eq:recurrence-grid-scale}
\ell_{Mj}=\ell_0 2^{-Mj}=r_j/32=16r_j/K_0.
\end{equation}
We can therefore choose a generation-$Mj$ base box $\widehat Q$ such that
\[
\{\bw:d_a(\bw,\bz)<2r_j/K_0\}\subset\widehat Q.
\]
Since $\theta<1/(8K_0)$, we have $r_j/K_0+r_{j+1}/4<2r_j/K_0$. For every $\bzeta\in\Sigma$ with $d_a(\bzeta,\bz)<r_{j+1}/4$, the triangle inequality gives
\[
\{\bzeta\}\cup Q_{r_j/K_0}(\bzeta)\subset\widehat Q.
\]
In particular, the same $\widehat Q$ contains every such $\bzeta$, thus $t_{\bzeta}\le\tau_{\widehat Q}$ by~\eqref{eq:singular-box-time-cutoff}. Inside $Q_{r_j/K_0}^*(\bzeta)$ we have $t<t_{\bzeta}$ and $0<y<r_j/K_0<\ell_{Mj}$, so~\eqref{eq:truncated-boxes} gives the first inclusion in~\eqref{eq:selected-cylinder-inclusions}.
\smallbreak

For any generation-$n$ box $Q$ with $n\ge0$ and $\Sigma\cap\overline Q\ne\varnothing$, compactness gives a point $\bzeta_Q\in\Sigma\cap\overline Q$ with $t_{\bzeta_Q}=\tau_Q$. If $(\bx,y,t)\in Q^\dagger$, then~\eqref{eq:truncated-boxes} and~\eqref{eq:base-box-diameter} give
\[
t<t_{\bzeta_Q},\qquad 0<y<\ell_n,\qquad d_a((\bx,t),\bzeta_Q)<2\ell_n.
\]
Hence $Q^\dagger\subset Q_{2\ell_n}^*(\bzeta_Q)$. In particular, since $\bz\in\Sigma\cap\widehat Q$, we can take $\widehat{\bzeta}=\bzeta_{\widehat Q}$. By~\eqref{eq:base-box-diameter} and~\eqref{eq:recurrence-grid-scale},
\[
d_a(\bz,\widehat{\bzeta})<2\ell_{Mj}=r_j/16,\qquad
\widehat Q^\dagger\subset Q_{2\ell_{Mj}}^*(\widehat{\bzeta})\subset Q_{r_j/4}^*(\widehat{\bzeta}).
\]
This proves~\textup{(i)}.
\smallbreak

Finally, $2\ell_n\le R/16$, and $Q^\dagger=\varnothing$ if $\Sigma\cap\overline Q=\varnothing$. Thus~\eqref{eq:singular-cylinder-union} gives, for every base box $Q$ of generation $n\ge0$ in every grid,
\begin{equation}\label{eq:all-box-localization}
Q^\dagger\subset V_\Sigma(R).
\end{equation}
Thus we complete the proof of Lemma \ref{lem:common-backward-box}.
\end{proof}

Now, we apply Proposition~\ref{prop:mixed-dyadic-trace} with $g=|\bgrad\bW|$ on $\R^4_+\times(0,T)$ and $g=0$ elsewhere, where $\bW$ is the gradient extension from Definition~\ref{def:extensions}. Set $\dd\lambda=g^2y^b\dd\bx\dd y\dd t$. By~\eqref{eq:E},
\begin{equation}\label{eq:dissipation-measure-cylinder}
\lambda(Q_r^*(\bz))=r^{5-4a}\mathcal{E}(\bz,r)
\quad\bigl(Q_r(\bz)\Subset\R^3\times(0,T)\bigr).
\end{equation}
The total dissipation bound~\eqref{eq:global-dissipation} gives
\[
\lambda(V_\Sigma(R))
\le\lambda(\R^4_+\times\R)
=\int_{\R^4_+\times(0,T)}|\bgrad \bW|^2y^b\dd \bx\dd y\dd t<\infty.
\]
To use~\eqref{eq:local-W-energy} at the nearby center $\widehat{\bzeta}$ in~\eqref{eq:selected-cylinder-inclusions}, take the local supremum of $\mathcal Y$ from~\eqref{eq:quantities}. Set
\begin{equation}\label{eq:singular-localization}
\mathcal{F}_\Sigma(\bz,r)=\sup_{\substack{\bzeta\in\Sigma\\d_a(\bzeta,\bz)<r/4}}\mathcal{Y}(\bzeta,r),
\quad \bz\in\Sigma,\quad0<r\le R.
\end{equation}
For each fixed $0<r\le R$, the regularity threshold $\sigma_a$ from Lemma~\ref{lem:sym-regularity} gives a lower bound by~\eqref{eq:sym-epsilon}. Together with~\eqref{eq:fixed-scale-uniform-bound}, this yields
\begin{equation}\label{eq:singular-local-sup-bounds}
\sigma_a\le \mathcal{F}_\Sigma(\bz,r)\le\sup_{\bzeta\in\Sigma}\mathcal{Y}(\bzeta,r)<\infty,
\qquad \bz\in\Sigma.
\end{equation}
For $c\ge0$,
\begin{equation*}
\{\bz\in\Sigma:\mathcal{F}_\Sigma(\bz,r)>c\}
=\Sigma\cap\bigcup_{\substack{\bzeta\in\Sigma\\\mathcal{Y}(\bzeta,r)>c}}
\{\bz:d_a(\bz,\bzeta)<r/4\}.
\end{equation*}
The right-hand side is relatively open in $\Sigma$. Thus $\mathcal{F}_\Sigma(\cdot,r)$ is lower semicontinuous and hence Borel measurable.
\smallbreak

The next proposition bounds the weighted sum over scales by an initial term and a term
involving only the dissipation in $V_\Sigma(R)$.

\begin{proposition}[Cumulative scale estimate on the singular set]\label{prop:mixed-cumulative}
Let $\Sigma$ and $R$ be as above and let $\mu$ be a finite nonnegative Borel measure supported on $\Sigma$. Suppose that for some $C_\mu\ge0$ we have
\begin{equation}\label{eq:mixed-continuous-growth}
\mu(Q_s(\bz))\le C_\mu s^{5-4a}m(s)
\quad (\bz\in\R^3\times\R,\ 0<s\le R/4).
\end{equation}
Then for the scale ratio $\theta$ of Lemma~\ref{lem:recurrence} and every integer $N\ge 1$, 
\begin{equation}\label{eq:mixed-cumulative}
\begin{aligned}
(\log4)\mu(\Sigma)\sum_{j=0}^{N-1}\frac1{\sqrt{m(R\theta^j)}}&\le\frac1{\sqrt{m(R)}} \int_\Sigma\log\frac{\mathcal{F}_\Sigma(\bz,R)}{\sigma_a}\dd\mu(\bz) \\
&\quad+C_a\bigl(1+\sigma_a^{-1/2}\bigr)\sqrt{C_\mu\mu(\Sigma)\lambda(V_\Sigma(R))}.
\end{aligned}
\end{equation}
Here $C_a$ depends only on $a$.
\end{proposition}

\begin{proof}
\textbf{Step 1. Estimating the error on a common truncated box.}
Write $F_j(\bz)=\mathcal F_\Sigma(\bz,r_j)$, where $r_j=R\theta^j$. Fix $\bz\in\Sigma$ and an integer $j\ge0$. For every $\bzeta\in\Sigma$ with $d_a(\bzeta,\bz)<r_{j+1}/4$, we have $\mathcal Y(\bzeta,r_j)\le F_j(\bz)$ by $r_{j+1}<r_j$ and~\eqref{eq:singular-localization}. Substituting this bound into~\eqref{eq:mixed-recurrence} gives
\begin{equation}\label{eq:mixed-center-recurrence}
\mathcal Y(\bzeta,r_{j+1})
\le\tfrac14 F_j(\bz)+C_a\bigl(1+\sigma_a^{-1/2}\bigr)
\sqrt{F_j(\bz)}\,e(\bzeta,r_j/K_0).
\end{equation}

For a generation-$n$ base box $Q$, $n\ge0$, in any grid from Lemma~\ref{lem:common-backward-box}, let $e_Q$ be as in~\eqref{eq:dyadic-energy-quantities} and set
\begin{equation}\label{eq:box-cost-coefficient}
\omega_Q=
\begin{cases}
\displaystyle\frac{\ell_n^{(5-4a)/2}e_Q}{\sqrt{m(\ell_n)\lambda(Q^\dagger)}},
    &\lambda(Q^\dagger)>0,\\[4pt]
0, &\lambda(Q^\dagger)=0 .
\end{cases}
\end{equation}
Choose $\widehat Q$ and $\widehat{\bzeta}$ as in
Lemma~\ref{lem:common-backward-box}\textup{(i)}. By the first inclusion
in~\eqref{eq:selected-cylinder-inclusions}, the integrals defining $e(\bzeta,r_j/K_0)$
are bounded by the corresponding integrals on $\widehat Q^\dagger$.
The normalizations differ by the fixed factor $16^{2(7-2a)/p-2a-2}$
because $\ell_{Mj}=16r_j/K_0$. Thus
\begin{equation}\label{eq:mixed-box-comparison}
e(\bzeta,r_j/K_0)\le C_a e_{\widehat Q}
\qquad \bigl(\bzeta\in\Sigma,\ d_a(\bzeta,\bz)<r_{j+1}/4\bigr).
\end{equation}
For the reverse comparison with the quadratic energy, use the second
inclusion in~\eqref{eq:selected-cylinder-inclusions} and
$(r_j/4)/\ell_{Mj}=8$. The estimate~\eqref{eq:local-W-energy} at
$\widehat{\bzeta}$ and the inequality $d_a(\bz,\widehat{\bzeta})<r_j/4$ yield
\begin{equation}\label{eq:mixed-box-mass}
\ell_{Mj}^{4a-5}\lambda(\widehat Q^\dagger)
\le 8^{5-4a}\mathcal E(\widehat{\bzeta},r_j/4)
\le C_a\mathcal Y(\widehat{\bzeta},r_j)\le C_a F_j(\bz).
\end{equation}
The gauge conditions~\eqref{eq:gauge} and $\ell_{Mj}=r_j/32$ also give
\[
m(\ell_{Mj})\le(r_j/\ell_{Mj})^{5-4a}m(r_j)=32^{5-4a}m(r_j).
\]
Combining this with~\eqref{eq:box-cost-coefficient}, \eqref{eq:mixed-box-comparison}, and~\eqref{eq:mixed-box-mass} gives
\begin{equation}\label{eq:mixed-box-error}
e(\bzeta,r_j/K_0)\le C_a e_{\widehat Q}
=C_a\sqrt{m(\ell_{Mj})\ell_{Mj}^{4a-5}\lambda(\widehat Q^\dagger)}\,\omega_{\widehat Q}
\le C_a\sqrt{m(r_j)F_j(\bz)}\,\omega_{\widehat Q}.
\end{equation}
If $\lambda(\widehat Q^\dagger)=0$, then $e_{\widehat Q}=0$ by Proposition~\ref{prop:mixed-dyadic-trace}, so~\eqref{eq:mixed-box-error} still holds.
\smallbreak

\textbf{Step 2. The weighted logarithmic recurrence.}
Substitute~\eqref{eq:mixed-box-error} into~\eqref{eq:mixed-center-recurrence}. The same box $\widehat Q$ works for all $\bzeta\in\Sigma$ with $d_a(\bzeta,\bz)<r_{j+1}/4$. Take the supremum over these $\bzeta$ and multiply by $4/F_j(\bz)$, using $F_j(\bz)\ge\sigma_a>0$ from~\eqref{eq:singular-local-sup-bounds}, to obtain
\[
\frac{4F_{j+1}(\bz)}{F_j(\bz)}
\le 1+C_a\bigl(1+\sigma_a^{-1/2}\bigr)\sqrt{m(r_j)}\,\omega_{\widehat Q}.
\]
Take logarithms, use $\log(1+s)\le s$ for $s\ge0$, and divide by $\sqrt{m(r_j)}$ to get
\begin{equation}\label{eq:weighted-log-ratio}
\frac{\log4}{\sqrt{m(r_j)}}
\le \frac1{\sqrt{m(r_j)}}\log\frac{F_j(\bz)}{F_{j+1}(\bz)}
+C_a\bigl(1+\sigma_a^{-1/2}\bigr)\omega_{\widehat Q}.
\end{equation}
Since $m(r_{j+1})\ge m(r_j)$ and $\log(F_{j+1}(\bz)/\sigma_a)\ge0$, we have
\begin{equation}\label{eq:weighted-log-difference}
\frac1{\sqrt{m(r_j)}}\log\frac{F_j(\bz)}{F_{j+1}(\bz)}
\le \frac{\log(F_j(\bz)/\sigma_a)}{\sqrt{m(r_j)}}
-\frac{\log(F_{j+1}(\bz)/\sigma_a)}{\sqrt{m(r_{j+1})}}.
\end{equation}
Let $D$ range over the grids of Lemma~\ref{lem:common-backward-box} and write $D_n$ for the set of its generation-$n$ base boxes. Since $\bz\in\widehat Q$ and $\omega_Q\ge0$,
\begin{equation}\label{eq:weighted-grid-majorant}
\omega_{\widehat Q}\le\sum_D\sum_{Q\in D_{Mj}}\ind_Q(\bz)\,\omega_Q.
\end{equation}
The right-hand side is a countable sum of nonnegative Borel functions,
hence Borel measurable.
Substituting~\eqref{eq:weighted-log-difference} and~\eqref{eq:weighted-grid-majorant} into~\eqref{eq:weighted-log-ratio} yields
\begin{equation}\label{eq:all-grid-pointwise-cost}
\frac{\log4}{\sqrt{m(r_j)}}
\le \frac{\log(F_j(\bz)/\sigma_a)}{\sqrt{m(r_j)}}
-\frac{\log(F_{j+1}(\bz)/\sigma_a)}{\sqrt{m(r_{j+1})}}
+C_a\bigl(1+\sigma_a^{-1/2}\bigr)
\sum_D\sum_{Q\in D_{Mj}}\ind_Q(\bz)\,\omega_Q.
\end{equation}

\textbf{Step 3. Bounding the cumulative error and summing over scales.}
The cylinder mass bound transfers to the grid because each generation-$n$ base box $Q$, $n\ge0$, lies in $Q_{2\ell_n}(\bcQ)$ by~\eqref{eq:base-box-cylinder}, with $2\ell_n\le R/16$. Combining~\eqref{eq:mixed-continuous-growth} with $m(2\ell_n)\le m(\ell_n)$ gives
\begin{equation*}
\mu(Q)\le\mu\bigl(Q_{2\ell_n}(\bcQ)\bigr)
\le C_\mu(2\ell_n)^{5-4a}m(2\ell_n)
\le2^{5-4a}C_\mu\ell_n^{5-4a}m(\ell_n).
\end{equation*}

By~\eqref{eq:all-box-localization}, every truncated box of generation $n\ge0$ in the selected grids lies in $V_\Sigma(R)$. Apply Proposition~\ref{prop:mixed-dyadic-trace} with $n_0=0$ and $g\ind_{V_\Sigma(R)}$ in place of $g$. The restriction preserves $e_Q$ in~\eqref{eq:box-cost-coefficient}, and the measure $\nu=\lambda|_{V_\Sigma(R)}$ satisfies $\nu(Q^\dagger)=\lambda(Q^\dagger)$ and $\nu(\R^4_+\times\R)=\lambda(V_\Sigma(R))$.
\smallbreak

Use Tonelli's theorem and the identity $\int_\Sigma\ind_Q\dd\mu=\mu(Q)$. Since $Mj$ increases strictly, we may enlarge the sum to all $n\ge0$ and apply~\eqref{eq:mixed-dyadic-trace} on each of the at most $3^4$ grids. This gives
\begin{equation}\label{eq:integrated-mixed-cost}
\begin{aligned}
&\sum_{j\ge0}\int_\Sigma
\sum_{D}\sum_{Q\in D_{Mj}}
\ind_Q(\bz)\,\omega_Q\dd\mu(\bz)
=\sum_{D}\sum_{j\ge0}\sum_{Q\in D_{Mj}}
\mu(Q)\omega_Q\\
&\le\sum_{D}\sum_{n\ge0}\sum_{Q\in D_n}
\mu(Q)\omega_Q
\le C_a\sqrt{C_\mu\mu(\Sigma)\lambda(V_\Sigma(R))}.
\end{aligned}
\end{equation}
Integrate~\eqref{eq:all-grid-pointwise-cost} against $\mu$ and sum over $j=0,\ldots,N-1$. The intermediate logarithms cancel, and~\eqref{eq:integrated-mixed-cost} bounds the error. Thus
\begin{equation*}
\begin{aligned}
(\log4)\mu(\Sigma)\sum_{j=0}^{N-1}\frac1{\sqrt{m(r_j)}}
&\le\frac1{\sqrt{m(R)}}\int_\Sigma\log\frac{F_0(\bz)}{\sigma_a}\dd\mu(\bz)
-\frac1{\sqrt{m(r_N)}}\int_\Sigma\log\frac{F_N(\bz)}{\sigma_a}\dd\mu(\bz)\\
&\quad+C_a\bigl(1+\sigma_a^{-1/2}\bigr)\sqrt{C_\mu\mu(\Sigma)\lambda(V_\Sigma(R))}.
\end{aligned}
\end{equation*}
Since $F_N(\bz)\ge\sigma_a$, by \eqref{eq:singular-local-sup-bounds}, the second
term on the right-hand side is nonpositive; dropping it and using $F_0(\bz)=\mathcal F_\Sigma(\bz,R)$ yield \eqref{eq:mixed-cumulative}.
\end{proof}

\section{Proof of the main theorem}\label{sec:mainproof}
We apply Proposition~\ref{prop:mixed-cumulative} to a Frostman measure. In the divergent case, the left-hand side of~\eqref{eq:mixed-cumulative} tends to infinity. In the convergent case, we show that both terms on the right can be bounded by a small multiple of the limiting sum.

\subsection{The weight sum and the function \texorpdfstring{$\Psi_m$}{Psi m}}
We first compare the sum of the weights with its integral and estimate the change in $\Psi_m$ when the radius increases.

\begin{lemma}[Estimates for $\Psi_m$]\label{lem:Psi-properties}
Suppose that $m$ satisfies~\eqref{eq:gauge}. If the integral in Theorem~\ref{thm:main} is finite, then
\begin{equation}\label{eq:Psi-comparison}
\Psi_m(r)\ge\frac2{5-4a},\qquad \Psi_m(R)\le\Psi_m(r)+\log(R/r)
\quad (0<r\le R\le r_*).
\end{equation}
Independently of the finiteness assumption, we have
\begin{equation}\label{eq:Psi-convergence}
\int_0^R\frac{\dd r}{r\sqrt{m(r)}}<\infty
\quad\Longleftrightarrow\quad
\sum_{j\ge0}\frac1{\sqrt{m(R\theta^j)}}<\infty
\quad (0<\theta<1,\ 0<R\le r_*).
\end{equation}
When these quantities are finite,
\begin{equation}\label{eq:Psi-sum}
\log(1/\theta)\sum_{j\ge1}\frac1{\sqrt{m(R\theta^j)}}
\le\int_0^R\frac{\dd r}{r\sqrt{m(r)}}
\le \log(1/\theta)\sum_{j\ge0}\frac1{\sqrt{m(R\theta^j)}}.
\end{equation}
In particular,
\begin{equation}\label{eq:Psi-sum-lower}
\frac{\Psi_m(R)}{\log(1/\theta)\sqrt{m(R)}}
\le\sum_{j\ge0}\frac1{\sqrt{m(R\theta^j)}}.
\end{equation}
\end{lemma}
\begin{proof}
Suppose first that the integral in Theorem~\ref{thm:main} is finite. For $0<s<r\leq r_*$, the gauge conditions~\eqref{eq:gauge} give $1\le\sqrt{m(s)/m(r)}\le(r/s)^{(5-4a)/2}$, so
\[
\int_0^r\frac{\dd\rho}{\rho\sqrt{m(\rho)}}
\ge\frac1{\sqrt{m(r)}}\int_0^r(\rho/r)^{(5-4a)/2}\frac{\dd\rho}{\rho}
=\frac2{(5-4a)\sqrt{m(r)}}.
\]
Multiplying by $\sqrt{m(r)}$ yields the lower bound in~\eqref{eq:Psi-comparison}.
\smallbreak

To obtain the upper bound in~\eqref{eq:Psi-comparison}, split the integral for $\Psi_m(R)$ at $r$ and use the monotonicity of $m$ to get
\[
\Psi_m(R) =\sqrt{m(R)}\int_0^r\frac{\dd\rho}{\rho\sqrt{m(\rho)}} +\int_r^R\sqrt{\frac{m(R)}{m(\rho)}}\frac{\dd\rho}{\rho} \le\Psi_m(r)+\log(R/r).
\]
For the series comparison, monotonicity of $m$ bounds the integrand factor $1/\sqrt{m(r)}$ by its endpoint values on each interval $[R\theta^{j+1},R\theta^j]$, $j\ge0$. Thus
\[
\frac{\log(1/\theta)}{\sqrt{m(R\theta^{j+1})}}
\le\int_{R\theta^{j+1}}^{R\theta^j}\frac{\dd r}{r\sqrt{m(r)}}
\le\frac{\log(1/\theta)}{\sqrt{m(R\theta^j)}}.
\]
Sum over $0\le j<N$ and fix $R$ and $\theta$. Since $R\theta^N\downarrow0$ as $N\to\infty$, monotone convergence gives~\eqref{eq:Psi-convergence} and, in the finite case,~\eqref{eq:Psi-sum}. Multiplying the  upper bound in~\eqref{eq:Psi-sum} by $\sqrt{m(R)}$ and using \eqref{eq:Psi} gives~\eqref{eq:Psi-sum-lower}.
\end{proof}

\subsection{The initial-scale estimate}
We return to the ratio $\theta=2^{-M}$ from Lemma~\ref{lem:recurrence}.
In the convergent case, the initial logarithm in~\eqref{eq:mixed-cumulative}
must be small relative to $\Psi_m(R)$. The following estimate provides
this control uniformly over the compact sets used below.

\begin{lemma}[Uniform initial-scale estimate]\label{lem:sym-initial-error}
Let $K\Subset\R^3\times(0,T)$ be compact and let $G\subset \mathcal{S}\cap K$. Suppose the integral in Theorem~\ref{thm:main} is finite. Let $0<R_0\le r_*$ satisfy $Q_{R_0}(\bz)\Subset\R^3\times(0,T)$ for every $\bz\in G$. Assume that for some $0<\varepsilon\le1$,
\begin{equation}\label{eq:uniform-symmetric-growth}
\mathcal{E}(\bz,r)\le\varepsilon\Psi_m(r)^2,
\qquad \bz\in G,\quad 0<r\le R_0.
\end{equation}
There is a radius $0<R_1\le R_0$ such that
\begin{equation}\label{eq:sym-initial-error}
0\le\log\frac{\mathcal{Y}(\bz,r)}{\sigma_a}
\le C_a\bigl(1+\sigma_a^{-1/2}\bigr)\sqrt\varepsilon\,\Psi_m(r)
\quad (\bz\in G,\ 0<r\le R_1),
\end{equation}
where $C_a$ depends only on $a$,  and $R_1$ can be chosen independently of $m$ and $G$ satisfying the hypotheses. Moreover, for any nonempty compact $\Sigma\subset G$, the local supremum $\mathcal{F}_\Sigma$ from~\eqref{eq:singular-localization} satisfies
\begin{equation}\label{eq:initial-local-sup-bound}
0\le\log\frac{\mathcal{F}_\Sigma(\bz,r)}{\sigma_a}\le C_a\bigl(1+\sigma_a^{-1/2}\bigr)\sqrt\varepsilon\,\Psi_m(r)
\quad (\bz\in\Sigma,\ 0<r\le R_1).
\end{equation}
\end{lemma}
\begin{proof}
 We may assume $G\ne\varnothing$, as otherwise~\eqref{eq:sym-initial-error} and~\eqref{eq:initial-local-sup-bound} are vacuous.
 \smallbreak

\textbf{Step 1. Iteration over geometric scales.}
Fix $\bz\in G$ and $0<r\le R_0$. Apply $e\le C_a\mathcal{E}$ from Lemma~\ref{lem:new-tail}, the inclusion $Q_{r/K_0}^*(\bz)\subset Q_r^*(\bz)$ in~\eqref{eq:E}, and \eqref{eq:uniform-symmetric-growth}, it holds that 
\begin{equation*}
e(\bz,r/K_0)
\le C_a\mathcal{E}(\bz,r/K_0)
\le C_aK_0^{5-4a}\mathcal{E}(\bz,r)
\le C_a\varepsilon\Psi_m(r)^2.
\end{equation*}
Here we absorb $K_0^{5-4a}$ into the constant $C_a$. Since $G\subset \mathcal{S}$, the recurrence~\eqref{eq:mixed-recurrence} and completion of the square give
\begin{equation*}
\begin{aligned}
\mathcal{Y}(\bz,\theta r)
&\le\frac14\mathcal{Y}(\bz,r)+C_a\bigl(1+\sigma_a^{-1/2}\bigr)\sqrt{\mathcal{Y}(\bz,r)}\,e(\bz,r/K_0) \\
&\le\left(\frac12\sqrt{\mathcal{Y}(\bz,r)}+C_a\bigl(1+\sigma_a^{-1/2}\bigr)e(\bz,r/K_0)\right)^2.
\end{aligned}
\end{equation*}
Taking square roots and applying the preceding bound on $e$ gives
\begin{equation}\label{eq:initial-sqrt-recurrence}
\begin{aligned}
\sqrt{\mathcal{Y}(\bz,\theta r)}
\le&\frac12\sqrt{\mathcal{Y}(\bz,r)}+C_a\bigl(1+\sigma_a^{-1/2}\bigr)e(\bz,r/K_0)
\\
\le&\frac12\sqrt{\mathcal{Y}(\bz,r)}+C_a\bigl(1+\sigma_a^{-1/2}\bigr)\varepsilon\Psi_m(r)^2.
\end{aligned}
\end{equation}

Choose $0<r_0\le R_0$ with $Q_{r_0}(\bz)\Subset\R^3\times(0,T)$ for all $\bz\in K$. Then $\sup_{\bzeta\in K}\mathcal{Y}(\bzeta,r_0)<\infty$ by Lemma~\ref{lem:parameter-properties} and~\eqref{eq:fixed-scale-uniform-bound}. For $\bz\in G$ and $0<r\le\theta r_0$, take $N$ so that the starting radius lies between $\theta r_0$ and $r_0$:
\begin{equation*}
N=\left\lfloor\frac{\log(r_0/r)}{\log(1/\theta)}\right\rfloor,
\qquad \theta r_0<r\theta^{-N}\le r_0.
\end{equation*}
Since $r\theta^{-N}/r_0>\theta$ and $\theta$ depends only on $a$, the scale comparison~\eqref{eq:sym-scale-comparison} gives
\begin{equation*}
\sqrt{\mathcal{Y}(\bz,r\theta^{-N})}
\le C_a\left(\frac{r\theta^{-N}}{r_0}\right)^{-(5-2a)/2}\sqrt{\mathcal{Y}(\bz,r_0)}
\le C_a\left(\sup_{\bzeta\in K}\mathcal{Y}(\bzeta,r_0)\right)^{1/2}.
\end{equation*}
For $1\le k\le N$, the radii satisfy $r\le r\theta^{-k}\le r_0\le R_0$. Using first the upper bound and then the
positive lower bound in \eqref{eq:Psi-comparison}, we obtain 
\begin{equation*}
\Psi_m(r\theta^{-k})\le\Psi_m(r)+k\log(1/\theta)\le C_a(1+k)\Psi_m(r).
\end{equation*}
The geometric weights absorb the resulting quadratic growth in $k$, giving
\begin{equation}\label{eq:initial-error-sum}
\sum_{k=1}^N2^{-(k-1)}\Psi_m(r\theta^{-k})^2
\le C_a\Psi_m(r)^2\sum_{k\ge1}2^{-(k-1)}(1+k)^2
\le C_a\Psi_m(r)^2.
\end{equation}
Iterate~\eqref{eq:initial-sqrt-recurrence} from $r\theta^{-N}$ down to $r$. The starting term decays geometrically, and~\eqref{eq:initial-error-sum} bounds the sum of the errors, namely,
\begin{equation}\label{eq:initial-polynomial-bound}
\begin{aligned}
\sqrt{\mathcal{Y}(\bz,r)}
&\le2^{-N}\sqrt{\mathcal{Y}(\bz,r\theta^{-N})}
+C_a\bigl(1+\sigma_a^{-1/2}\bigr)\varepsilon\sum_{k=1}^N2^{-(k-1)}\Psi_m(r\theta^{-k})^2\\
&\le C_a2^{-N}\left(\sup_{\bzeta\in K}\mathcal{Y}(\bzeta,r_0)\right)^{1/2}
+C_a\bigl(1+\sigma_a^{-1/2}\bigr)\varepsilon\Psi_m(r)^2.
\end{aligned}
\end{equation}

\textbf{Step 2. A uniform bound for the logarithm.}
Choose $N_0\ge1$ large enough so that the first term in the last line of \eqref{eq:initial-polynomial-bound} is at most $\sqrt{\sigma_a}$ for $N\geq N_0$. Precisely, require
\begin{equation}\label{eq:initial-radius-choice}
C_a2^{-N_0}\left(\sup_{\bzeta\in K}\mathcal{Y}(\bzeta,r_0)\right)^{1/2}
\le\sqrt{\sigma_a},
\qquad R_1=r_0\theta^{N_0}.
\end{equation}
Use the coefficient $C_a$ from the last line of  \eqref{eq:initial-polynomial-bound}. The choice in~\eqref{eq:initial-radius-choice} involves neither the weight nor the set $G$. If $0<r\le R_1$, then $N\ge N_0$. Dividing \eqref{eq:initial-polynomial-bound} by $\sqrt{\sigma_a}$ gives
\begin{equation*}
\sqrt{\frac{\mathcal{Y}(\bz,r)}{\sigma_a}}
\le1+C_a\sigma_a^{-1/2}\bigl(1+\sigma_a^{-1/2}\bigr)\varepsilon\Psi_m(r)^2.
\end{equation*}
By~\eqref{eq:sym-epsilon} the logarithm is nonnegative. For the upper bound, using $\log(1+s)\le2\sqrt s$ for $s\ge0$ and $\sqrt{x(1+x)}\le1+x$ with $x=\sigma_a^{-1/2}$, it follows that 
\begin{equation*}
0\le\log\frac{\mathcal{Y}(\bz,r)}{\sigma_a}
\le2\log\Bigl(1+C_a\sigma_a^{-1/2}\bigl(1+\sigma_a^{-1/2}\bigr)\varepsilon\Psi_m(r)^2\Bigr)
\le C_a\bigl(1+\sigma_a^{-1/2}\bigr)\sqrt\varepsilon\,\Psi_m(r).
\end{equation*}
For any nonempty compact $\Sigma\subset G$, take the local supremum in~\eqref{eq:sym-initial-error} as in~\eqref{eq:singular-localization}. Then for $\bz\in\Sigma$ and $0<r\le R_1$,
\begin{equation*}
0\le\log\frac{\mathcal{F}_\Sigma(\bz,r)}{\sigma_a}
=\sup_{\substack{\bzeta\in\Sigma\\d_a(\bzeta,\bz)<r/4}}
\log\frac{\mathcal{Y}(\bzeta,r)}{\sigma_a}
\le C_a\bigl(1+\sigma_a^{-1/2}\bigr)\sqrt\varepsilon\,\Psi_m(r).
\qedhere
\end{equation*}
\end{proof}

\subsection{Frostman measures with a mass lower bound}
The cumulative estimate requires an upper bound on the mass of every small cylinder. In the convergent case we also need a lower bound on the total mass relative to the gauge at a single scale. We obtain both bounds from one measure.

\begin{lemma}[Locally normalized Frostman measure]\label{lem:gauge-frostman}
Let $m$ satisfy~\eqref{eq:gauge}, set $h(r)=r^{5-4a}m(r)$, and let $G\subset\R^3\times\R$ be compact with $\mathcal H^h_{d_a}(G)>0$.
Given $0<\overline R\le r_*$, there exist $0<R\le\overline R$, a center $\bz_b$, a nonempty compact set
$\Sigma=G\cap\overline{Q_R(\bz_b)}$, and a nonzero finite positive Borel measure $\mu$ supported on $\Sigma$ such that
\begin{equation}\label{eq:normalized-density}
\mu(\Sigma)\ge\frac12h(R),\qquad
\mu(Q_s(\bz))\le h(s)
\quad(\bz\in\R^3\times\R,\ 0<s\le\overline R).
\end{equation}
\end{lemma}
\begin{proof}
\textbf{Step 1. An upper bound on cylinder masses.}
To apply Frostman's theorem with the covering cost as a diameter, set $d_h=h\circ d_a$. Extend $h$ by $h(0)=0$ and $h(r)=h(r_*)$ for $r>r_*$.
By~\eqref{eq:gauge} and~\eqref{eq:gauge-log-continuity}, the extended function is continuous, nondecreasing, and positive on $(0,\infty)$. For $r\in(0,r_*]$ the ratio $h(r)/r=r^{4-4a}m(r)$ is nonincreasing because $4-4a<0$ and $m$ is nonincreasing. For $r>r_*$ it equals $h(r_*)/r$, so the ratio remains nonincreasing on $(0,\infty)$.
For $s,t>0$, comparing the ratio at $s$ and $t$ with its value at $s+t$ gives
\begin{equation}\label{eq:gauge-subadditive}
h(s)+h(t)\ge\frac{s}{s+t}h(s+t)+\frac{t}{s+t}h(s+t)=h(s+t).
\end{equation}
Monotonicity and~\eqref{eq:gauge-subadditive} transfer the triangle inequality in~\eqref{eq:metric} to $d_h$. Since $h$ vanishes only at zero, $d_h$ is a metric. For $s>0$, choose $\delta>0$ with $h(\delta)<s$. By monotonicity, $d_a(\bz,\bz')<\delta$ implies $d_h(\bz,\bz')<s$, and $d_h(\bz,\bz')<h(s)$ implies $d_a(\bz,\bz')<s$, with $h(s)>0$. The two metrics induce the same topology and Borel sets, so $(G,d_h)$ is compact.
\smallbreak

For each nonempty $F\subset G$, continuity and monotonicity ensure that
\begin{equation}\label{eq:gauge-diameter}
\operatorname{diam}_{d_h}F
=\sup_{\bz,\bz'\in F}h\bigl(d_a(\bz,\bz')\bigr)
=h\Bigl(\sup_{\bz,\bz'\in F}d_a(\bz,\bz')\Bigr)
=h\bigl(\operatorname{diam}_{d_a}F\bigr).
\end{equation}
Every cylinder $Q_r(\bz)$ has $\operatorname{diam}_{d_a}Q_r(\bz)=2r$. For a nonempty set $F$ of $d_a$-diameter $\rho>0$, choose $(\bx_0,t_0)\in F$. Then $F\subset Q_{2\rho}(\bx_0,\sup_{\bz\in F}t_{\bz}+\rho^{2a})$. Singletons can be covered by cylinders of arbitrarily small total cost. At sufficiently small scales,~\eqref{eq:doubling} bounds the cost of converting either cover to the other by a factor of $2^{5-4a}$. Thus positivity in~\eqref{eq:hausdorff} implies positivity for the gauge measure defined by $d_a$-diameters. By~\eqref{eq:gauge-diameter}, the gauge cost is the $d_h$-diameter. Small diameters in the two metrics are equivalent, so $(G,d_h)$ has positive one-dimensional Hausdorff measure.
\smallbreak

Applying Frostman's theorem~\cite[Theorem 8.17, pp.~120--121]{Mattila} with exponent $1$ to $(G,d_h)$ yields $\delta_0>0$ and a nonzero finite positive Radon measure $\mu_0$ on $G$ such that
\begin{equation}\label{eq:metric-frostman}
\mu_0(F)\le\operatorname{diam}_{d_h}F
\quad\bigl(F\subset G\ \text{Borel},\ \operatorname{diam}_{d_h}F<\delta_0\bigr).
\end{equation}
Extend $\mu_0$ by zero outside $G$. Since $\lim_{r\downarrow0}h(r)=0$, choose $0<r_F\le\min\{\overline R,r_*/2\}$ with $h(2r_F)<\delta_0$. For $0<s\le r_F$ and $G\cap Q_s(\bz)\ne\varnothing$,~\eqref{eq:gauge-diameter} gives
\begin{equation*}
\operatorname{diam}_{d_h}\bigl(G\cap Q_s(\bz)\bigr)
\le h(2s)\le h(2r_F)<\delta_0.
\end{equation*}
Apply~\eqref{eq:metric-frostman} to $G\cap Q_s(\bz)$ and use~\eqref{eq:doubling}. Hence
\begin{equation}\label{eq:frostman}
\mu_0(Q_s(\bz))\le h(2s)\le2^{5-4a}h(s),
\qquad \bz\in\R^3\times\R,\quad 0<s\le r_F.
\end{equation}

\textbf{Step 2. Local mass normalization.}
For $r_F<s\le\overline R$, monotonicity of $h$ gives $\mu_0(Q_s(\bz))/h(s)\le\mu_0(G)/h(s)\le\mu_0(G)/h(r_F)$. Combining this with~\eqref{eq:frostman} gives
\begin{equation}\label{eq:frostman-density-sup}
\mathcal{B}=\sup_{\bz\in\R^3\times\R,\ 0<s\le\overline R}
\frac{\mu_0(Q_s(\bz))}{h(s)}
\le\max\left\{2^{5-4a},\frac{\mu_0(G)}{h(r_F)}\right\}<\infty.
\end{equation}
Cover $G$ by open cylinders $Q_s(\bz)$ with $s\le\overline R$ and take a finite subcover by compactness. Since $\mu_0(G)>0$, one of these cylinders has positive mass. Hence $\mathcal{B}>0$.
\smallbreak

By the definition of the supremum, choose $\bz_b$ and
$0<R\le\overline R$ with $\mu_0(Q_R(\bz_b))\ge \mathcal{B}h(R)/2$.
Set $\Sigma=G\cap\overline{Q_R(\bz_b)}$ and
$\mu=\mathcal{B}^{-1}\mu_0|_\Sigma$. The closure ensures that $\Sigma$ is compact.
Since $G\cap Q_R(\bz_b)\subset\Sigma$ and $\mu_0$ vanishes outside $G$,
\[
\mu(\Sigma)=\mathcal{B}^{-1}\mu_0(\Sigma)
\ge \mathcal{B}^{-1}\mu_0(Q_R(\bz_b))\ge\frac12h(R).
\]
For every center and $0<s\le\overline R$, the definition of $\mathcal{B}$ in~\eqref{eq:frostman-density-sup} gives
\[
\mu(Q_s(\bz))=\mathcal{B}^{-1}\mu_0(\Sigma\cap Q_s(\bz))
\le \mathcal{B}^{-1}\mu_0(Q_s(\bz))\le h(s).
\]
Thus, we complete the proof of Lemma \ref{lem:gauge-frostman}.
\end{proof}

\subsection{Completion of the proof}

\begin{proof}[Proof of Theorem~\ref{thm:main}]
Let $K_\ell\Subset\R^3\times(0,T)$ be an increasing sequence of compact sets with union $\R^3\times(0,T)$. Fix $\ell$ and set $K=K_\ell$. Since the time coordinates of points in $K$ stay a positive distance from the boundary of $(0,T)$, choose $0<\rho_K\le r_*$ such that $Q_{\rho_K}(\bz)\Subset\R^3\times(0,T)$ for every $\bz\in K$.
\smallbreak

\textbf{(i) The integral in Theorem~\ref{thm:main} diverges.}
Suppose $\mathcal H^h_{d_a}(\mathcal S\cap K)>0$. Since $\mathcal S$ is relatively closed, $G=\mathcal S\cap K$ is compact. Apply Lemma~\ref{lem:gauge-frostman} with $\overline R=\rho_K$ to obtain $0<R\le\overline R$, a nonempty compact set $\Sigma\subset G$, and a measure $\mu$ satisfying~\eqref{eq:normalized-density}. In particular,~\eqref{eq:mixed-continuous-growth} holds with $C_\mu=1$, so Proposition~\ref{prop:mixed-cumulative} gives~\eqref{eq:mixed-cumulative}.
\smallbreak

At the fixed radius $R$, the bound~\eqref{eq:fixed-scale-uniform-bound} in Lemma~\ref{lem:parameter-properties} controls the supremum in~\eqref{eq:singular-localization}. Since $\mu(\Sigma)$ is finite, this and the total dissipation bound~\eqref{eq:global-dissipation} give
\begin{equation*}
\begin{aligned}
\frac1{\sqrt{m(R)}}\int_\Sigma\log\frac{\mathcal{F}_\Sigma(\bz,R)}{\sigma_a}\dd\mu(\bz)
&\le\frac{\mu(\Sigma)}{\sqrt{m(R)}}
\log\frac{\sup_{\bzeta\in\Sigma}\mathcal{Y}(\bzeta,R)}{\sigma_a}<\infty,\\
\lambda(V_\Sigma(R))&\le\lambda(\R^4_+\times\R)<\infty.
\end{aligned}
\end{equation*}
Thus for fixed $R,\Sigma,\mu$, the right-hand side of~\eqref{eq:mixed-cumulative} is finite and independent of $N$. By Lemma~\ref{lem:Psi-properties}, \eqref{eq:Psi-convergence}, and $\mu(\Sigma)>0$ from~\eqref{eq:normalized-density},
\[
\lim_{N\to\infty}(\log4)\mu(\Sigma)
\sum_{j=0}^{N-1}\frac1{\sqrt{m(R\theta^j)}}=\infty.
\]
This contradicts~\eqref{eq:mixed-cumulative} and proves $\mathcal H^h_{d_a}(\mathcal{S}\cap K)=0$.
\smallbreak

\textbf{(ii) The integral in Theorem~\ref{thm:main} converges.} We first prove the conclusion under a uniform growth bound
and then pass to the pointwise condition.
\smallbreak 

\textbf{Step 1. Bounding the initial and dissipation terms at the same scale.}
Let $G\subset \mathcal{S}\cap K$ be compact and suppose that~\eqref{eq:uniform-symmetric-growth} holds for every $\bz\in G$ and $0<r\le R_0$, with $0<R_0\le\rho_K$ and $0<\varepsilon\le1$. Suppose that $\mathcal H^h_{d_a}(G)>0$.
\smallbreak

By Lemma~\ref{lem:sym-initial-error}, the same radius $R_1$ in~\eqref{eq:initial-local-sup-bound} works for every nonempty compact $\Sigma\subset G$. Choose $0<\overline R<\min\{R_1,R_0/3\}$ and apply Lemma~\ref{lem:gauge-frostman}. It gives $0<R\le\overline R$, a center $\bz_b$, a nonempty compact set $\Sigma=G\cap\overline{Q_R(\bz_b)}$, and a measure $\mu$ satisfying~\eqref{eq:normalized-density}. In particular, $\mu(\Sigma)>0$ and~\eqref{eq:mixed-continuous-growth} holds with $C_\mu=1$. We apply Proposition~\ref{prop:mixed-cumulative} and divide~\eqref{eq:mixed-cumulative} by $\mu(\Sigma)$ to obtain
\begin{equation}\label{eq:normalized-cumulative}
\begin{aligned}
(\log4)\sum_{j=0}^{N-1}\frac1{\sqrt{m(R\theta^j)}}&\le\frac1{\mu(\Sigma)\sqrt{m(R)}} \int_\Sigma\log\frac{\mathcal{F}_\Sigma(\bz,R)}{\sigma_a}\dd\mu(\bz) \\
&\quad+C_a\bigl(1+\sigma_a^{-1/2}\bigr)\sqrt{\frac{\lambda(V_\Sigma(R))}{\mu(\Sigma)}}.
\end{aligned}
\end{equation}
Integrating~\eqref{eq:initial-local-sup-bound} at $r=R<R_1$ against $\mu/\mu(\Sigma)$ and dividing by $\sqrt{m(R)}$, we obtain
\begin{equation}\label{eq:integrated-initial-bound}
\frac1{\mu(\Sigma)\sqrt{m(R)}}\int_\Sigma
\log\frac{\mathcal{F}_\Sigma(\bz,R)}{\sigma_a}\dd\mu(\bz)
\le C_a\bigl(1+\sigma_a^{-1/2}\bigr)\sqrt\varepsilon\,
\frac{\Psi_m(R)}{\sqrt{m(R)}}.
\end{equation}
To bound the dissipation on $V_\Sigma(R)$, enclose it in a single cylinder. Because the cylinders extend backward in time, compactness lets us choose $\bz_0\in\Sigma$ with the latest time $t_{\bz_0}=\max_{\bzeta\in\Sigma}t_{\bzeta}$. Since $\Sigma\subset\overline{Q_R(\bz_b)}$, we have $0\le t_{\bz_0}-t_{\bzeta}\le R^{2a}$ for all $\bzeta\in\Sigma$. Thus any $(\bx,y,t)\in Q_R^*(\bzeta)$ satisfies
\[
\begin{aligned}
&|\bx-\bx_{\bz_0}|
\le |\bx-\bx_{\bzeta}|+|\bx_{\bzeta}-\bx_{\bz_b}|+|\bx_{\bz_b}-\bx_{\bz_0}|
 <R+R+R=3R,\\
&0<t_{\bz_0}-t=(t_{\bz_0}-t_{\bzeta})+(t_{\bzeta}-t)
 <R^{2a}+R^{2a}<(3R)^{2a},\qquad 0<y<R.
\end{aligned}
\]
By~\eqref{eq:backward-cylinder}, these bounds give $Q_R^*(\bzeta)\subset Q_{3R}^*(\bz_0)$ for each $\bzeta\in\Sigma$. Taking the union in~\eqref{eq:singular-cylinder-union} gives
\begin{equation}\label{eq:localized-cylinder-inclusion}
V_\Sigma(R)\subset Q_{3R}^*(\bz_0).
\end{equation}
Since $\bz_0\in G$ and $3R<R_0$, the dissipation bound~\eqref{eq:uniform-symmetric-growth} gives
\begin{equation}\label{eq:three-radius-dissipation}
\mathcal{E}(\bz_0,3R)\le\varepsilon\Psi_m(3R)^2\,.
\end{equation}
To express the dissipation bound~\eqref{eq:three-radius-dissipation} in terms of $\Psi_m(R)$, apply both inequalities in~\eqref{eq:Psi-comparison}, it holds
\begin{equation}\label{eq:Psi-three-radius}
\frac{\Psi_m(3R)}{\Psi_m(R)}
\le1+\frac{\log3}{\Psi_m(R)}
\le1+\frac{5-4a}{2}\log3.
\end{equation}
By~\eqref{eq:normalized-density}, $R^{5-4a}/\mu(\Sigma)\le2/m(R)$. The inclusion~\eqref{eq:localized-cylinder-inclusion} and the identity~\eqref{eq:dissipation-measure-cylinder} reduce the dissipation bound to~\eqref{eq:three-radius-dissipation} and~\eqref{eq:Psi-three-radius},
\begin{equation}\label{eq:localized-dissipation-bound}
\begin{aligned}
\frac{\lambda(V_\Sigma(R))}{\mu(\Sigma)}
&\le\frac{\lambda(Q_{3R}^*(\bz_0))}{\mu(\Sigma)}
=\frac{(3R)^{5-4a}\mathcal{E}(\bz_0,3R)}{\mu(\Sigma)}\\
&\le\frac{\varepsilon(3R)^{5-4a}\Psi_m(3R)^2}{\mu(\Sigma)}\\
&\le C_a\varepsilon\frac{R^{5-4a}\Psi_m(R)^2}{\mu(\Sigma)}
\le C_a\varepsilon\frac{\Psi_m(R)^2}{m(R)}.
\end{aligned}
\end{equation}

\textbf{Step 2. The contradiction for small dissipation.}
Taking square roots in~\eqref{eq:localized-dissipation-bound} gives
\begin{equation*}
\sqrt{\frac{\lambda(V_\Sigma(R))}{\mu(\Sigma)}}
\le C_a\sqrt\varepsilon\,\frac{\Psi_m(R)}{\sqrt{m(R)}}.
\end{equation*}
Insert this bound and~\eqref{eq:integrated-initial-bound} into~\eqref{eq:normalized-cumulative}. Let $N\to\infty$ with $R,\Sigma,\mu$ fixed and apply~\eqref{eq:Psi-sum-lower} to obtain
\begin{equation}\label{eq:main-common-factor-comparison}
\frac{\log4}{\log(1/\theta)}
\frac{\Psi_m(R)}{\sqrt{m(R)}}
\le(\log4)
\sum_{j\ge0}\frac1{\sqrt{m(R\theta^j)}}
\le C_a\bigl(1+\sigma_a^{-1/2}\bigr)\sqrt\varepsilon\,
\frac{\Psi_m(R)}{\sqrt{m(R)}}.
\end{equation}
Cancel the positive finite factor $\Psi_m(R)/\sqrt{m(R)}$ in~\eqref{eq:main-common-factor-comparison} to obtain
\begin{equation}\label{eq:necessary-dissipation-threshold}
\frac{\log4}{\log(1/\theta)}\le C_a\bigl(1+\sigma_a^{-1/2}\bigr)\sqrt\varepsilon.
\end{equation}
With $C_a$ as in the preceding bound and with $\theta$ and $\sigma_a$ fixed in terms of $a$, choose $\varepsilon=\varepsilon(a)$ so that
\begin{equation}\label{eq:smallness-choices}
0<\varepsilon\le1,\qquad
C_a\bigl(1+\sigma_a^{-1/2}\bigr)\sqrt\varepsilon<\frac{\log4}{\log(1/\theta)}.
\end{equation}
This choice contradicts~\eqref{eq:necessary-dissipation-threshold}. Thus every compact $G\subset \mathcal S\cap K$ satisfying~\eqref{eq:uniform-symmetric-growth} on a common range of radii with the $\varepsilon$ in~\eqref{eq:smallness-choices} satisfies
\begin{equation}\label{eq:uniform-compact-null}
\mathcal H^h_{d_a}(G)=0.
\end{equation}

\textbf{Step 3. The pointwise limsup condition.}
For $\varepsilon$ as in~\eqref{eq:smallness-choices}, set $\varepsilon_*(a)=\varepsilon/4$. For each $\bz\in\mathcal S\cap K$ satisfying the limsup condition in~\eqref{eq:main-convergent}, the inequality $\mathcal E(\bz,r)\le\varepsilon\Psi_m(r)^2$ holds for all sufficiently small $r$, with a radius bound that may depend on $\bz$. Choose $R_j\downarrow0$ with $0<R_j\le\rho_K$ and collect the points for which the inequality holds throughout $(0,R_j]$:
\begin{equation}\label{eq:uniform-radius-sets}
G_j=\mathcal{S}\cap K\cap\bigcap_{0<r\le R_j}
\{\bz:\mathcal{E}(\bz,r)\le\varepsilon\Psi_m(r)^2\}.
\end{equation}
By Lemma~\ref{lem:parameter-properties}, $\mathcal E(\cdot,r)$ is continuous at each fixed $r$. Hence $\{\bz\in\mathcal S\cap K:\mathcal E(\bz,r)\le\varepsilon\Psi_m(r)^2\}$ is closed in $\mathcal S\cap K$, and each intersection in~\eqref{eq:uniform-radius-sets} is compact. The sets increase, $G_j\subset G_{j+1}$, since the radii $R_j$ decrease. The strict inequality $\varepsilon_*(a)=\varepsilon/4<\varepsilon$ gives
\begin{equation*}
\mathcal{S}\cap K\cap\Big\{\bz:\limsup_{r\downarrow0}\frac{\mathcal{E}(\bz,r)}{\Psi_m(r)^2}\le\varepsilon_*(a)\Big\}
\subset\bigcup_{j\ge1}G_j.
\end{equation*}
Apply~\eqref{eq:uniform-compact-null} with $G=G_j$ and $R_0=R_j$ to obtain $\mathcal H^h_{d_a}(G_j)=0$. Countable subadditivity then yields
\begin{equation*}
\mathcal H^h_{d_a}\Big(
 \mathcal{S}\cap K\cap\Big\{\bz:\limsup_{r\downarrow0}
 \frac{\mathcal{E}(\bz,r)}{\Psi_m(r)^2}\le\varepsilon_*(a)\Big\}\Big)
\le\sum_{j\ge1}\mathcal H^h_{d_a}(G_j)=0.
\end{equation*}

Since $\varepsilon_*(a)$ is independent of $\ell$, taking the union over the compact exhaustion $\{K_\ell\}$ and using countable subadditivity gives~\eqref{eq:main-divergent} in case~\textup{(i)} and~\eqref{eq:main-convergent} in case~\textup{(ii)}.
\end{proof}

\section*{Funding}
This work is partially supported by the National Natural Science Foundation of China (Nos.\ 12571252, 11401202), and the Natural Science Foundation of Hunan Province (No.\ 2023JJ10059).

\section*{Data Availability Statement}
No datasets were generated or analyzed in this theoretical study.

\section*{Conflict of interest}
The authors declare that they have no conflict of interest in this work.

\section*{Disclosure on AI use} 
The authors acknowledge the use of OpenAI's generative AI tool ChatGPT for assistance in exploring andchecking mathematical arguments and in revising the exposition of the manuscript. 
After using this tool, the authors thoroughly verified all mathematical arguments and take full responsibility for the accuracy and content of the manuscript.


\begin{thebibliography}{99}
\setstretch{1.00}\small
\setlength{\itemsep}{1.6pt plus .4pt}
\setlength{\parsep}{0pt}
\setlength{\parskip}{0pt}
\interlinepenalty=10000

\bibitem{ABR}
S. Axler, P. Bourdon and W. Ramey. \emph{Harmonic Function Theory}.
2nd ed. Springer, New York, 2001.


\bibitem{BMR}
D. Barbato, F. Morandin and M. Romito. Global regularity for a slightly supercritical hyperdissipative Navier--Stokes system.
\emph{Anal. PDE} \textbf{7} (2014), 2009--2027.



\bibitem{Brezis}
H. Brezis. \emph{Functional Analysis, Sobolev Spaces and Partial Differential Equations}.
Universitext. Springer, New York, 2011.




\bibitem{CKN}
L. Caffarelli, R. Kohn and L. Nirenberg. Partial regularity of suitable weak solutions of the Navier--Stokes equations.
\emph{Comm. Pure Appl. Math.} \textbf{35} (1982), 771--831.


\bibitem{CS}
L. Caffarelli and L. Silvestre. An extension problem related to the fractional Laplacian.
\emph{Comm. Partial Differential Equations} \textbf{32} (2007), 1245--1260.


\bibitem{CW}
Y. Chen and C. Wei. Partial regularity of solutions to the fractional Navier--Stokes equations.
\emph{Discrete Contin. Dyn. Syst.} \textbf{36} (2016), 5309--5322.


\bibitem{CL}
H. J. Choe and J. L. Lewis. On the singular set in the Navier--Stokes equations.
\emph{J. Funct. Anal.} \textbf{175} (2000), 348--369.

\bibitem{CY}
H. J. Choe and M. Yang. Hausdorff measure of the singular set in the incompressible magnetohydrodynamic equations.
\emph{Comm. Math. Phys.} \textbf{336} (2015), 171--198.



\bibitem{Coiculescu}
M. P. Coiculescu. Partial regularity and blowup for an averaged three-dimensional Navier--Stokes equation.
\emph{J. Funct. Anal.} \textbf{292} (2027), no.~3, Article 111721.



\bibitem{CDLM}
M. Colombo, C. De Lellis and A. Massaccesi. The generalized Caffarelli--Kohn--Nirenberg theorem for the hyperdissipative Navier--Stokes system.
\emph{Comm. Pure Appl. Math.} \textbf{73} (2020), 609--663.


\bibitem{Colombo-Haffter}
M. Colombo and S. Haffter. Global regularity for the hyperdissipative Navier--Stokes equation below the critical order.
\emph{J. Differential Equations} \textbf{275} (2021), 815--836.


\bibitem{CoraMusina2022}
G. Cora and R. Musina. The $s$-polyharmonic extension problem and higher-order fractional Laplacians.
\emph{J. Funct. Anal.} \textbf{283} (2022), no.~5, Article 109555.



\bibitem{DM2004}
F. Duzaar and G. Mingione.
Regularity for degenerate elliptic problems via $p$-harmonic approximation.
\emph{Ann. Inst. H. Poincar\'e C Anal. Non Lin\'eaire}
\textbf{21} (2004), 735--766.


\bibitem{Grafakos}
L. Grafakos. \emph{Classical Fourier Analysis}.
3rd ed. Springer, New York, 2014.


\bibitem{HK}
T. Hyt\"onen and A. Kairema. Systems of dyadic cubes in a doubling metric space.
\emph{Colloq. Math.} \textbf{126} (2012), no.~1, 1--33.

\bibitem{KP}
N. H. Katz and N. Pavlovi\'c. A cheap Caffarelli--Kohn--Nirenberg inequality for the Navier--Stokes equation with hyper-dissipation.
\emph{Geom. Funct. Anal.} \textbf{12} (2002), 355--379.


\bibitem{LR}
Z. Lei and X. Ren. Quantitative partial regularity of the Navier--Stokes equations and applications.
\emph{Adv. Math.} \textbf{445} (2024), Article 109654.


\bibitem{FLin}
F. Lin. A new proof of the Caffarelli--Kohn--Nirenberg theorem.
\emph{Comm. Pure Appl. Math.} \textbf{51} (1998), 241--257.


\bibitem{Lin2026Gauge}
Y. Lin. A logarithmic refinement of CKN partial regularity.
Preprint, 6 October 2026 (GitHub revision  \texttt{dd3ae61}).\, \url{https://github.com/CoolRmal/FluidSingularSets/blob/dd3ae61ce421a634818f52a6e11a8b78dd1bfc97/papers/log-squared.tex}.


\bibitem{Lions}
J.-L. Lions. \emph{Quelques m\'ethodes de r\'esolution des probl\`emes aux limites non lin\'eaires}.
\'Etudes math\'ematiques. Dunod and Gauthier-Villars, Paris, 1969.


\bibitem{Liu2026}
Q. Liu. Partial regularity and number of singular points of the hyperdissipative Navier--Stokes equations.
\emph{J. Nonlinear Sci.} \textbf{36} (2026), Article 16.


\bibitem{Mattila}
P. Mattila. \emph{Geometry of Sets and Measures in Euclidean Spaces: Fractals and Rectifiability}.
Cambridge Studies in Advanced Mathematics, vol.~44. Cambridge University Press, Cambridge, 1995.


\bibitem{Ozanski}
W. S. O\.za\'nski. Partial regularity of Leray--Hopf weak solutions to the incompressible Navier--Stokes equations with hyperdissipation.
\emph{Anal. PDE} \textbf{16} (2023), 747--783.


\bibitem{RWW16}
W. Ren, Y. Wang and G. Wu. Partial regularity of suitable weak solutions to the multi-dimensional generalized magnetohydrodynamics equations.
\emph{Commun. Contemp. Math.} \textbf{18} (2016), Article 1650018.

\bibitem{RWW}
W. Ren, Y. Wang and G. Wu. Remarks on the singular set of suitable weak solutions for the three-dimensional Navier--Stokes equations.
\emph{J. Math. Anal. Appl.} \textbf{467} (2018), 807--824.




\bibitem{scheffer1976}
V. Scheffer. Partial regularity of solutions to the Navier--Stokes equations.
\emph{Pacific J. Math.} \textbf{66} (1976), 535--552.

\bibitem{scheffer1977}
V. Scheffer. Hausdorff measure and the Navier--Stokes equations.
\emph{Comm. Math. Phys.} \textbf{55} (1977), 97--112.

\bibitem{scheffer1980}
V. Scheffer. The Navier--Stokes equations on a bounded domain.
\emph{Comm. Math. Phys.} \textbf{73} (1980), 1--42.


\bibitem{TY}
L. Tang and Y. Yu. Partial regularity of suitable weak solutions to the fractional Navier--Stokes equations.
\emph{Comm. Math. Phys.} \textbf{334} (2015), 1455--1482.

\bibitem{TYErr}
L. Tang and Y. Yu. Erratum to: Partial regularity of suitable weak solutions to the fractional Navier--Stokes equations.
\emph{Comm. Math. Phys.} \textbf{335} (2015), 1057--1063.


\bibitem{Tao}
T. Tao. Global regularity for a logarithmically supercritical hyperdissipative Navier--Stokes equation.
\emph{Anal. PDE} \textbf{2} (2009), 361--366.


\bibitem{TianXin1999}
G. Tian and Z. Xin. Gradient estimation on Navier--Stokes equations.
\emph{Comm. Anal. Geom.} \textbf{7} (1999), 221--257.


\bibitem{WWZ}
Y. Wang, G. Wu and D. Zhou. A regularity criterion at one scale without pressure for suitable weak solutions to the Navier--Stokes equations.
\emph{J. Differential Equations} \textbf{267} (2019), 4673--4704.




\bibitem{Yang2013}
R. Yang. On higher order extensions for the fractional Laplacian.
arXiv:1302.4413, 2013.

\end{thebibliography}
\end{document}